\documentclass[11pt,oneside,a4paper,reqno]{amsart}
\usepackage[a4paper,
  top=2.5cm,
  bottom=2.5cm,
  left=2.25cm,
  right=2.25cm
]{geometry}
\usepackage{amssymb}
\usepackage{microtype}
\usepackage{float,needspace}
\usepackage{booktabs,graphicx}
\usepackage{tikz}
\usetikzlibrary{arrows.meta,calc,patterns,decorations.pathreplacing}
\usepackage{enumitem}
\usepackage[colorlinks=true,linkcolor=blue!45!black,citecolor=blue!45!black,urlcolor=blue!45!black]{hyperref}
\theoremstyle{plain}
\newtheorem{theorem}{Theorem}[section]
\newtheorem{lemma}[theorem]{Lemma}
\newtheorem{proposition}[theorem]{Proposition}

\theoremstyle{definition}
\newtheorem{definition}[theorem]{Definition}
\theoremstyle{remark}
\newtheorem{remark}[theorem]{Remark}
\newcommand{\conv}{\operatorname{conv}}
\newcommand{\area}{\operatorname{area}}
\newcommand{\dist}{\operatorname{dist}}
\newcommand{\ip}[2]{\langle #1,#2\rangle}
\newcommand{\RR}{\mathbb R}
\newcommand{\ZZ}{\mathbb Z}
\newcommand{\thstar}{\theta_*}
\newcommand{\Astar}{A_*}
\newcommand{\lstar}{\lambda_*}
\newcommand{\geomfigcoords}{%
  \pgfmathsetmacro{\figc}{(9+sqrt(3)+(5+2*sqrt(3))*sqrt(17-8*sqrt(3)))/26}%
  \pgfmathsetmacro{\figs}{sqrt(3)/2-(sqrt(3)-1)*\figc}%
  \pgfmathsetmacro{\figlam}{(5+sqrt(3))/8}%
  \coordinate (Lone) at ({\figlam-\figc},\figs);%
  \coordinate (Ltwo) at (\figlam,0);%
  \coordinate (Tone) at (0,0);%
  \coordinate (Ttwo) at (.5,0);%
  \coordinate (Tthree) at (.25,{sqrt(3)/4});%
  \coordinate (Rthree) at (.5,.25);%
  \coordinate (Rfour) at (0,.25);%
}
\title{Minimum-area convex hulls of three objects and Moser's worm problem}
\author{Tirasan Khandhawit}
\address{Department of Mathematics, Faculty of Science, Mahidol University, Bangkok, Thailand}
\email{\href{mailto:tirasan.kha@mahidol.ac.th}{tirasan.kha@mahidol.ac.th}}
\subjclass[2020]{Primary 52A10; Secondary 52A40}
\keywords{Moser's worm problem, convex hull, mixed area, geometric optimization}
\hypersetup{pdftitle={Minimum-area convex hulls of three objects and Moser's worm problem},
            pdfauthor={Tirasan Khandhawit},
            pdfkeywords={Moser's worm problem, convex hull, mixed area, geometric optimization}}
\begin{document}

\begin{abstract}
We study the minimum area of the convex hull of three independently
placed planar sets, motivated by Moser's convex worm problem. Two of
the sets are a unit segment and an equilateral triangle of side length
$1/2$. Let $R(a)$ be the $a\times((1-a)/2)$ rectangle, where
$1/3\le a<1$. When the third set is $R(a)$, we determine the exact
minimum for $a\in[a_c,1)$, including the $1/2\times 1/4$ rectangle.
Here $a_c\approx0.49535757$ is an explicitly characterized threshold.
For $a\in(a_c,1)$, the minimizing configuration is unique up to
isometries. We also determine the exact minimum and all minimizing
configurations when the third set is Keller's crinkled-worm
parallelogram. The proofs of the main results are analytic. We use
widths and mixed area to reduce the problem to angular minimization,
then analyze the supporting-line conditions for equality.
\end{abstract}
\maketitle

\section*{Introduction}

Given a collection of nonempty compact sets in the plane, we seek
independent isometric placements that minimize the area of the convex
hull of their union. We allow intersections, and each set may be replaced
by its convex hull without changing the problem.

For two convex sets with fixed orientations, a theorem of F\'ary and
R\'edei~\cite{FR50} says that the area of the convex hull of their union
is a convex function of the relative translation. When both sets are
centrally symmetric, the area is even as a function of the displacement
between their centers, so placing the centers together attains the
minimum over translations. If the two sets have parallel reflection
axes, the same argument applies to the displacement perpendicular to
the axes with the displacement along the axes held fixed. Thus a
minimum can be attained with the axes coincident.

These reductions suggest looking for minimizing configurations that
share symmetries of the individual sets. With three sets, even
convexity in the translation parameters can fail. For instance, the
convex hull of the three points $(0,0)$, $(1,t)$, and $(t,1)$ has
area $(1-t^2)/2$ for $-1\le t\le1$. The fixed rectangle problem
below gives an example in which the three objects have reflection
axes but no minimizing configuration has a common reflection axis.

The placement problem has also been studied algorithmically.
Ahn and Cheong~\cite{AC12} considered area and perimeter for two
convex figures under translations or rigid motions. Park, Bae, Alt,
and Ahn~\cite{PBAA16} studied translations of three convex polygons
with pairwise disjoint placements. Jung and Ahn~\cite{JA26} gave
approximation algorithms for minimum area under translations and rigid
motions for any fixed number $k\ge3$ of convex polygons. Here we study
exact minima
and all minimizing configurations for particular triples.

Our motivation is Moser's worm problem, which asks for a region of
least area containing a congruent copy of every planar arc of unit
length~\cite{MoserProblems}. We consider convex universal covers.
For a finite collection of unit arcs, any such cover contains
independent placements of their convex hulls. Thus the minimum area
for those placements is a lower bound for the area of a cover. See
Movshovich~\cite{Mov25} for a review of the worm problem and its
connections to arc draping.

Khandhawit and Sriswasdi~\cite{KS09} obtained the lower bound
$0.227498$ using a unit segment, an equilateral triangle of side
$1/2$, and a square of side $1/3$. Their grid search produced a
configuration of area about $0.22758967$ with no common reflection
axis, since neither symmetry direction of the segment is a symmetry
direction of the square in their reported placement. The exact minimum
for this square triple remains open. See Section~\ref{subsec:numerical-transition}
for numerical evidence at $a=1/3$.
Khandhawit, Pagonakis, and Sriswasdi~\cite{KPS13} considered a
rectangle of sides $1/2$ and $1/4$ in place of the square and used
Schaer's broadworm as a fourth object to obtain the bound $0.232239$.
Mazur~\cite{Mazur26} reported a lower bound greater than
$0.23743658226923856768$ by mixed-area estimates, and
Keller~\cite{Keller26} proved the lower bound $0.239$ by a
computer-assisted analysis of four unit polygonal arcs.

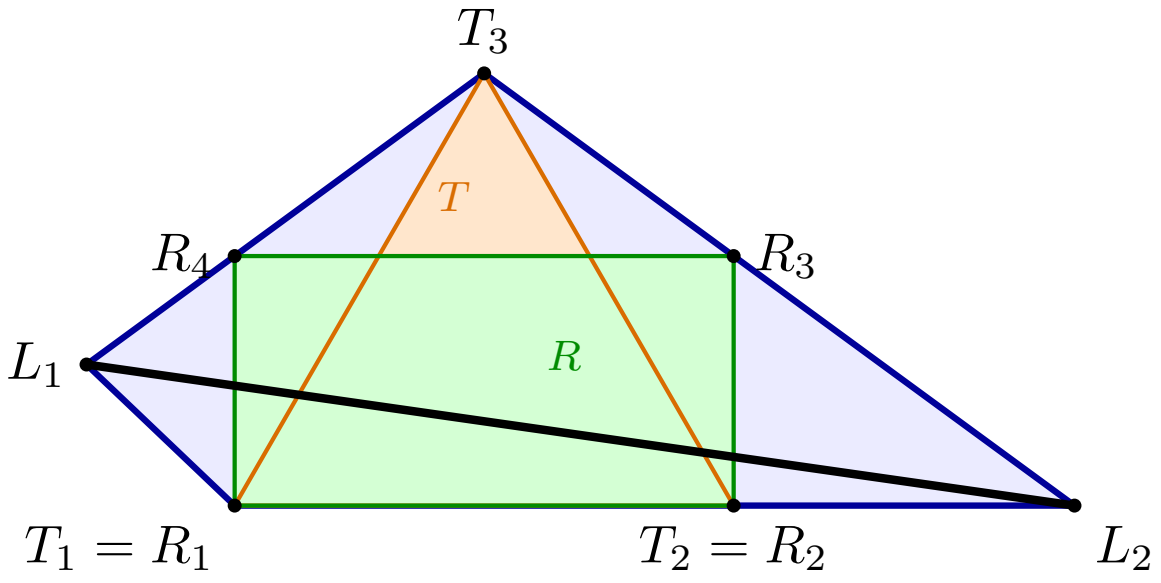
\begin{figure}[htbp]
\centering
\begin{tikzpicture}[scale=6.6,line cap=round,line join=round]
 \geomfigcoords
 \fill[blue!8] (Lone)--(Tone)--(Ltwo)--(Tthree)--cycle;
 \draw[very thick,blue!60!black] (Lone)--(Tone)--(Ltwo)--(Tthree)--cycle;
 \fill[orange!20] (Tone)--(Ttwo)--(Tthree)--cycle;
 \fill[green!17] (Tone)--(Ttwo)--(Rthree)--(Rfour)--cycle;
 \draw[thick,orange!85!black] (Tone)--(Ttwo)--(Tthree)--cycle;
 \draw[thick,green!55!black] (Tone)--(Ttwo)--(Rthree)--(Rfour)--cycle;
 \draw[ultra thick] (Lone)--(Ltwo);
 \foreach \p in {Lone,Ltwo,Tone,Ttwo,Tthree,Rthree,Rfour} \fill (\p) circle (.007);
 \node[left,font=\small] at (Lone) {$L_1$};
 \node[below right,font=\small] at (Ltwo) {$L_2$};
 \node[below left,font=\small] at (Tone) {$T_1=R_1$};
 \node[below,font=\small] at (Ttwo) {$T_2=R_2$};
 \node[above,font=\small] at (Tthree) {$T_3$};
 \node[right,font=\small] at (Rthree) {$R_3$};
 \node[left,font=\small] at (Rfour) {$R_4$};
 \node[font=\scriptsize,orange!85!black] at (.22,.31) {$T$};
 \node[font=\scriptsize,green!55!black] at (.33,.15) {$R$};
\end{tikzpicture}
\caption{A minimizing placement of the unit segment (black), the
equilateral triangle of side $1/2$ (orange), and the $1/2$ by $1/4$
rectangle (green). The triangle and rectangle share a side.
The blue outline bounds the convex hull, and the segment is a
diagonal of this quadrilateral.}
\label{fig:final}
\end{figure}

Throughout the paper, two of the objects are a unit segment $L$
and an equilateral triangle $T$ of side $1/2$. In Section~\ref{sec:A}
we take the third object to be the $1/2$ by $1/4$ rectangle from the
author's earlier work with Pagonakis and Sriswasdi.
The exact minimum is $0.231998641927\ldots$, and the minimizing
configuration is unique up to Euclidean isometries. The equality
directions preclude a common reflection axis. We treat this case
($a=1/2$ in the family below) first because the angular minimization
is simpler and the supporting-line contacts are easy to see in
Figure~\ref{fig:final}. The proof for the rectangle family follows
the same strategy.

In Section~\ref{sec:alpha}, the third object is the rectangle
$R(a)$ of sides $a$ and $(1-a)/2$, where $1/3\le a<1$. We determine
the exact minimum for $a\in[a_c,1)$, where
$a_c\approx0.4953575706$ is characterized by an equation from the
angular minimization. For $a>a_c$, we also prove uniqueness up to
isometries. In Section~\ref{sec:C}, we take the convex hull $C$ of
Keller's crinkled worm and determine the exact minimum
$0.2253034197\ldots$ and all minimizing configurations.

We use widths and mixed area to obtain a lower bound depending only
on the directions of the objects. After minimizing this bound,
we recover the relative positions from the equality conditions.
In particular, equality in the mixed-area estimate imposes contacts
with supporting lines that determine the translations.

\section{The \texorpdfstring{$L,T,R$}{L,T,R} problem}\label{sec:A}
Let $L$ be a unit segment, $T$ an equilateral triangle of side $1/2$, and
$R$ a rectangle with side lengths $1/2$ and $1/4$. We seek the minimum of
$\area(\conv(L\cup T\cup R))$ over independent isometric placements.
By a simultaneous isometry, we may fix
\[
 L=\overline{L_1L_2},\qquad L_1=(0,0),\quad L_2=(1,0),
\]
and write
\[
 A_L(T,R)=\area\bigl(\conv(L\cup T\cup R)\bigr).
\]
\begingroup
\setlength{\emergencystretch}{1em}
Label the triangle vertices $T_1,T_2,T_3$ counterclockwise and the
rectangle vertices $R_1,R_2,R_3,R_4$ counterclockwise, with
$\overline{T_1T_2}$ a triangle side and $\overline{R_1R_2}$ a long side.
These choices only label the placed bodies; relabeling by an intrinsic
symmetry does not change the configuration.\par
\endgroup

For a vector $v=(x,y)$, its counterclockwise quarter-turn is
$v^\perp=(-y,x)$. For an angle $\alpha$, let
\[
 e_\alpha=(\cos\alpha,\sin\alpha),\qquad
 e_\alpha^\perp=(-\sin\alpha,\cos\alpha).
\]
The triangle and rectangle directions will be denoted by $\psi$ and $\phi$,
respectively. Their vertices satisfy
\begin{align*}
 T_2-T_1&=\tfrac12e_\psi,&
 T_3-T_1&=\tfrac14e_\psi+\tfrac{\sqrt3}{4}e_\psi^\perp,\\
 R_2-R_1&=\tfrac12e_\phi,&
 R_4-R_1&=\tfrac14e_\phi^\perp,&
 R_3&=R_2+R_4-R_1.
\end{align*}
Thus the points $T_1,R_1$ specify translations, while $\psi,\phi$ specify
directions. For the placed bodies, $\psi$ is taken modulo $2\pi/3$ and
$\phi$ modulo $\pi$.

Let $\thstar\in(0,\pi/6)$ be the unique angle satisfying
\begin{equation}\label{eq:tie}
 \sin\thstar+(\sqrt3-1)\cos\thstar=\frac{\sqrt3}{2},
\end{equation}
and set
\begin{equation}\label{eq:value}
 \Astar=\frac{\sqrt3}{16}+\frac18\cos\thstar
      =\frac14\cos\left(\frac\pi6-\thstar\right)
      \approx 0.23199864192706928106\ldots.
\end{equation}
The existence and uniqueness of $\thstar$, and the identities above, are established in
Lemma~\ref{lem:angle}.

\begin{theorem}\label{thm:A}
For arbitrary independent isometric placements of $L,T,R$,
\[
 \min A_L(T,R)=\Astar.
\]
The minimizing configurations form a single orbit under Euclidean isometries.
\end{theorem}

\subsection{Support functions, widths, and mixed area}\label{subsec:prelim}

\begin{definition}\label{def:support}
Let $Q\subset\RR^2$ be a nonempty compact convex set. Its \emph{support
function} in direction $n \in S^1$ is
\[
 h_Q(n)=\max_{q\in Q}\ip qn.
\]
The line $\{p:\ip pn=h_Q(n)\}$ is the \emph{supporting line} of $Q$
with outward normal $n$: the set $Q$ lies in the corresponding closed
half-plane and meets this line. The \emph{width} of $Q$ in direction $n$ is
\[
 w_Q(n)=h_Q(n)+h_Q(-n).
\]
\end{definition}

For example, if $n=(1,0)$, the numbers $h_Q(n)$ and $-h_Q(-n)$
are the rightmost and leftmost horizontal coordinates of $Q$; their
difference is $w_Q(n)$. Widths are translation invariant, whereas
support functions also record the positions of supporting lines.

\begin{definition}\label{def:mixed}
For a convex polygon $P$ of positive area, let $\mathcal E(P)$ denote
its edges.
For a compact convex set $Q$, its \emph{mixed area} with $P$ is given by
\begin{equation}\label{eq:mixeddef}
 V(Q,P)=\frac12\sum_{E\in\mathcal E(P)}|E|h_Q(n_E),
\end{equation}
where $|E|$ is the length of $E$ and $n_E$ is its outward unit normal.
Mixed area extends by continuity to arbitrary compact convex sets,
including segments.
\end{definition}

One way to interpret mixed area is to enlarge $P$ by Minkowski addition:
\begin{equation}\label{eq:steiner}
 \area(P+tQ)=\area(P)+2tV(P,Q)+t^2\area(Q),\qquad t\ge0.
\end{equation}
Thus $2V(P,Q)$ measures the first-order area increase when a small
multiple of $Q$ is added to $P$. We recall the standard facts that we use
(see \cite[Ch.~5]{Schneider14}).

\begin{lemma}[Classical properties of mixed area]\label{lem:classical}
For compact convex sets $P,Q$ in the plane:
\begin{enumerate}[label=(\alph*),leftmargin=2em,nosep]
\item $V(P,Q)=V(Q,P)$, and mixed area is invariant under translating either argument;
\item $V(P,P)=\area(P)$;
\item if $Q_0\subseteq Q$, then $V(Q_0,P)\le V(Q,P)$.
\end{enumerate}
\end{lemma}

The equality condition needed below is particularly simple for polygons.

\begin{lemma}[Area and supporting-line contacts]\label{lem:contacts}
Let $K$ be a convex polygon of positive area and $Q\subseteq K$ a
compact convex set. Then
\begin{equation}\label{eq:supportdeficit}
 \area(K)-V(Q,K)
 =\frac12\sum_{E\in\mathcal E(K)}|E|
 \bigl(h_K(n_E)-h_Q(n_E)\bigr)\ge0.
\end{equation}
Equality holds if and only if $Q$ meets the supporting line of $K$
along every edge of $K$.
\end{lemma}
\begin{proof}
By Lemma~\ref{lem:classical}, $\area(K)=V(K,K)$.
Subtract the two edge sums in \eqref{eq:mixeddef}.
Every summand is nonnegative since $Q\subseteq K$, and every edge has
positive length. Thus equality holds exactly when
$h_Q(n_E)=h_K(n_E)$ for each edge, which means that $Q$ meets
the corresponding supporting line.
\end{proof}

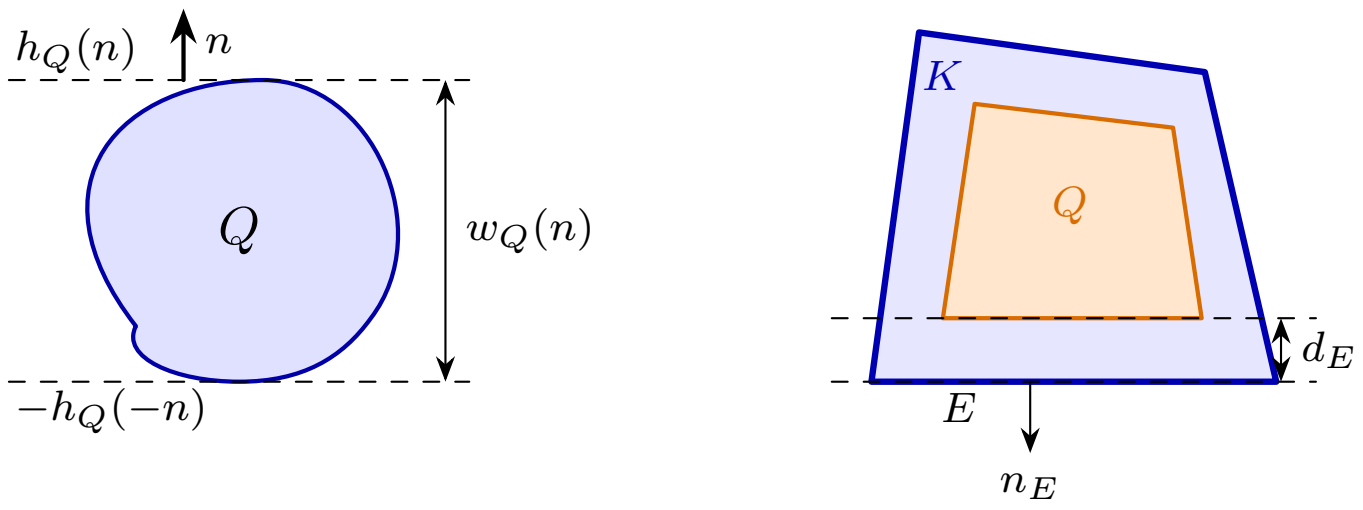
\begin{figure}[H]
\centering
\begin{tikzpicture}[>=Stealth,line cap=round,line join=round]
\begin{scope}[xshift=-3.05cm,scale=1.05]
 \fill[blue!12] (-.3,0)
    .. controls (-1,.9) and (-.4,1.55) .. (.5,1.55)
    .. controls (1.2,1.55) and (1.6,.6) .. (1.18,.05)
    .. controls (1,-.2) and (.75,-.35) .. (.35,-.35)
    .. controls (-.05,-.35) and (-.4,-.2) .. cycle;
 \draw[thick,blue!65!black] (-.3,0)
    .. controls (-1,.9) and (-.4,1.55) .. (.5,1.55)
    .. controls (1.2,1.55) and (1.6,.6) .. (1.18,.05)
    .. controls (1,-.2) and (.75,-.35) .. (.35,-.35)
    .. controls (-.05,-.35) and (-.4,-.2) .. cycle;
 \draw[dashed] (-1.1,-.35)--(1.8,-.35) (-1.1,1.55)--(1.8,1.55);
 \draw[<->] (1.65,-.35)--node[right,font=\scriptsize]{$w_Q(n)$}(1.65,1.55);
 \draw[->,thick] (0,1.55)--node[right,font=\scriptsize]{$n$}(0,2.0);
 \node[font=\small] at (.35,.6) {$Q$};
 \node[above right,inner sep=1pt,font=\scriptsize] at (-1.1,1.55) {$h_Q(n)$};
 \node[below right,inner sep=1pt,font=\scriptsize] at (-1.1,-.35) {$-h_Q(-n)$};
\end{scope}
\begin{scope}[xshift=2.55cm,scale=1.05]
 \fill[blue!10] (-1,-.35)--(1.55,-.35)--(1.1,1.6)--(-.7,1.85)--cycle;
 \draw[very thick,blue!70!black] (-1,-.35)--(1.55,-.35)--(1.1,1.6)--(-.7,1.85)--cycle;
 \fill[orange!20] (-.55,.05)--(1.08,.05)--(.9,1.25)--(-.35,1.4)--cycle;
 \draw[thick,orange!85!black] (-.55,.05)--(1.08,.05)--(.9,1.25)--(-.35,1.4)--cycle;
 \draw[dashed] (-1.25,-.35)--(1.8,-.35) (-1.25,.05)--(1.8,.05);
 \draw[<->] (1.58,-.35)--node[right,font=\scriptsize]{$d_E$}(1.58,.05);
 \draw[->] (0,-.35)--(0,-.8) node[below,font=\scriptsize]{$n_E$};
 \node[font=\scriptsize,blue!70!black] at (-.55,1.58) {$K$};
 \node[font=\scriptsize,orange!85!black] at (.25,.76) {$Q$};
 \node[font=\scriptsize] at (-.45,-.51) {$E$};
\end{scope}
\end{tikzpicture}
\caption{The left panel marks the signed coordinates $\ip{x}{n}$ of
the two supporting lines and their separation $w_Q(n)$.
Right: if $Q\subseteq K$, an edge $E$ of $K$ contributes a nonnegative
support gap $d_E=h_K(n_E)-h_Q(n_E)$ to \eqref{eq:supportdeficit}.
These weighted gaps need not be areas of separate protrusions.}
\label{fig:support}
\end{figure}

Figure~\ref{fig:support} illustrates the width and the supporting-line
gap for an edge.

We now record the two elementary bounds used in the proof. They apply
more generally than to our specific triangle and rectangle.

\begin{lemma}[Weighted-width and height bounds]\label{lem:bounds}\leavevmode
\begin{enumerate}[label=(\alph*),leftmargin=2em]
\item Let $K$ be a convex polygon containing a rectangle $R$ with side
lengths $a,b>0$. If $e$ is a unit vector along a side of length $a$, then
\begin{equation}\label{eq:rectanglewidth}
 \area(K)\ge V(K,R)=\frac a2w_K(e^\perp)+\frac b2w_K(e).
\end{equation}
Equality holds if and only if $R$ meets the supporting line of every
edge of $K$.

\item Let $K$ be a compact convex set containing a segment $L$ of length
$\ell>0$. Let $L'=\overline{pq}\subseteq K$ be another segment, and
let $e$ be a unit vector perpendicular to $L$. Then
\begin{equation}\label{eq:height}
 \area(K)\ge\frac\ell2 w_{L'}(e).
\end{equation}
If $w_{L'}(e)>0$, equality holds if and only if $L$ meets $L'$ and
\[
 K=\conv(L\cup L').
\]
\end{enumerate}
\end{lemma}
\begin{proof}
(a) Lemmas~\ref{lem:classical} and~\ref{lem:contacts} give
$\area(K)\ge V(R,K)=V(K,R)$ with the stated equality condition.
In the edge sum for $R$, the two edges of length $a$ have normals
$\pm e^\perp$, while the other pair has normals $\pm e$.

(b) Rotate and translate so that $L$ is horizontal at height zero,
and write $y(p)\le y(q)$. Put $y_- = \min\{0,y(p)\}$ and
$y_+ = \max\{0,y(q)\}$. The triangles with base $L$ and apices
at height $y_-$ and $y_+$ (using a point of $L$ when an extremal
height is zero) are contained in $K$ and have disjoint interiors. Thus
\begin{equation}\label{eq:two-triangles}
 \area(K)\ge \frac\ell2
 \bigl(\max\{0,y(q)\}-\min\{0,y(p)\}\bigr)
 \ge\frac\ell2\bigl(y(q)-y(p)\bigr)
 =\frac\ell2w_{L'}(e).
\end{equation}
Suppose that $w_{L'}(e)>0$ and equality holds. Equality in the
second inequality requires $y(p)\le0\le y(q)$. Set
\[
 U=\conv(L\cup\{p\})\cup\conv(L\cup\{q\}).
\]
The two triangles have disjoint interiors and their combined area is
$\area(K)$. Moreover, $U$ is a closed subset of $K$. Since
$w_{L'}(e)>0$, the convex set $K$ has nonempty interior. If
$K\setminus U$ were nonempty, a small neighborhood of any point in
this difference would contain a set of positive area in $K\setminus U$.
Thus $K=U$.

We show that $L$ meets $L'$. If $y(p)<0<y(q)$, the intersection
of $U$ with the line containing $L$ is exactly $L$. As $K=U$ is
convex, the segment $\overline{pq}$ lies in $U$; its intersection with
that line must therefore lie in $L$. If $y(p)=0<y(q)$, then $p\in L$:
otherwise the triangle with base $\conv(L\cup\{p\})$ and apex $q$
would have area strictly greater than $\ell y(q)/2$.
The case $y(p)<0=y(q)$ is analogous. Hence $L\cap L'\ne\varnothing$,
and $K=U=\conv(L\cup L')$.

Conversely, if $L$ meets $L'$ and $K=\conv(L\cup L')$,
then the two triangles fill $K$ with disjoint interiors. Their areas
add to $\ell w_{L'}(e)/2$, proving equality.
\end{proof}

The height bound is the elementary estimate used in
\cite[Lemma~2.2]{KPS13}. The rectangle bound is closely related to
\cite[Prop.~2.3]{KPS13} and to the polygonal mixed-area inequality of
\cite[Thm.~2.2]{Mazur26}; mixed-area symmetry and monotonicity provide
a concise derivation. The support-contact equality clause is what we
will use to determine the optimal placement.

\subsection{The translation-free angular bound}\label{subsec:angularbound}
We return to the $L,T,R$ problem. For the fixed unit segment,
\begin{equation}\label{eq:lwalpha}
 w_L(e_\alpha)=|\cos\alpha|.
\end{equation}
The widths of an equilateral triangle are periodic in direction. To
express them, we introduce the \emph{folded angle}
\[
 \delta(\alpha)=\dist\left(\alpha,\frac\pi3\ZZ\right)
 \in\left[0,\frac\pi6\right].
\]
It is even and $\pi/3$-periodic, with
\begin{equation}\label{eq:fold}
 \delta\left(\alpha+\frac\pi6\right)
 =\frac\pi6-\delta(\alpha).
\end{equation}
Since the three edge directions of $T$, taken modulo $\pi$, differ by
$\pi/3$, projection of those edges gives
\begin{equation}\label{eq:tw}
 w_T(e_\alpha)=\frac12\cos\delta(\alpha-\psi).
\end{equation}
Indeed, the width of a triangle in any direction equals the greatest
absolute projection of its three edges, and the nearest edge direction
modulo $\pi$ gives that projection.

We use the height estimate and the rectangle estimate separately.
Define
\begin{equation}\label{eq:g}
 g(\psi)=\frac14\cos\left(\frac\pi6-\delta(\psi)\right)
\end{equation}
and
\begin{align}\label{eq:f}
 f(\phi,\psi)={}&\frac14\max\left\{|\sin\phi|,
   \frac12\cos\left(\frac\pi6-\delta(\phi-\psi)\right)\right\}\notag\\
 &+\frac18\max\left\{|\cos\phi|,
   \frac12\cos\delta(\phi-\psi)\right\}.
\end{align}
Finally, let
\begin{equation}\label{eq:M}
 M(\phi,\psi)=\max\{f(\phi,\psi),g(\psi)\}.
\end{equation}

\begin{proposition}[Two-angle bound]\label{prop:screen}
For every placement of $T,R$ with directions $\psi,\phi$, respectively,
\begin{equation}\label{eq:screen}
 A_L(T,R)\ge M(\phi,\psi).
\end{equation}
\end{proposition}
\begin{proof}
Put $K=\conv(L\cup T\cup R)$. Choose triangle vertices $p,q$
with the smallest and largest vertical coordinates, respectively.
Lemma~\ref{lem:bounds}(b), applied to $L'=\overline{pq}$, gives
\[
 \area(K)\ge\frac12w_T(e_{\pi/2})
 =\frac14\cos\delta\left(\frac\pi2-\psi\right)=g(\psi).
\]
If equality holds, Lemma~\ref{lem:bounds}(b) also forces
$\overline{pq}$ to meet $L$ and
$K=\conv(L\cup\{p,q\})$.
For the other bound, $w_K(n)\ge\max\{w_L(n),w_T(n)\}$ in every
direction. Lemma~\ref{lem:bounds}(a), with $a=1/2$, $b=1/4$ and
$e=e_\phi$, gives
\begin{align*}
 \area(K)&\ge V(K,R)
 =\frac14w_K(e_\phi^\perp)+\frac18w_K(e_\phi)\\
 &\ge\frac14\max\{w_L(e_\phi^\perp),w_T(e_\phi^\perp)\}
       +\frac18\max\{w_L(e_\phi),w_T(e_\phi)\}
 =f(\phi,\psi),
\end{align*}
using \eqref{eq:lwalpha}, \eqref{eq:fold}, and \eqref{eq:tw}.
Taking the maximum proves the claim.
\end{proof}

Thus $M$ is an angular lower bound, not the actual hull area.

\subsection{The balancing angle and angular minimization}\label{subsec:minimax}

Before minimizing $M$ globally, we identify a plausible candidate.
For $\phi=\psi=\alpha$ near the eventual optimum, the relevant branches
are
\[
 f(\alpha,\alpha)=\frac{\sqrt3}{16}+\frac18\cos\alpha,
 \qquad g(\alpha)=\frac18\bigl(\sqrt3\cos\alpha+\sin\alpha\bigr).
\]
Equating them leads to \eqref{eq:tie}. This merely suggests a candidate;
we do not assume the minimizing angles agree.

\begin{lemma}[The distinguished angle]\label{lem:angle}
Equation \eqref{eq:tie} has exactly one solution
$\thstar\in(0,\pi/6)$. Moreover,
\begin{equation}\label{eq:strictangle}
 \frac{\sqrt3}{2}<\cos\thstar<1,
 \qquad 0<\sin\thstar<\sqrt3-\frac32<\frac14<\frac{\sqrt3}{4},
\end{equation}
and
\begin{equation}\label{eq:radical}
 \cos\thstar=
 \frac{9+\sqrt3+(5+2\sqrt3)\sqrt{17-8\sqrt3}}{26}.
\end{equation}
\end{lemma}
\begin{proof}
The function $\sin\alpha+(\sqrt3-1)\cos\alpha$ is strictly
increasing on $[0,\pi/6]$: its derivative is
$\cos\alpha-(\sqrt3-1)\sin\alpha>0$ there, because
$\cot\alpha\ge\sqrt3>\sqrt3-1$ for $0<\alpha\le\pi/6$.
Its values at $0$ and $\pi/6$ lie on opposite sides of $\sqrt3/2$.
The first bound in \eqref{eq:strictangle} follows from
$0<\thstar<\pi/6$, and the equation gives
\[
 \sin\thstar
 =\frac{\sqrt3}{2}-(\sqrt3-1)\cos\thstar
 <\sqrt3-\frac32<\frac14.
 \]
The defining equation also yields the area identities
\begin{align}\label{eq:intermediate}
 \Astar
 &=\frac18\left(\frac{\sqrt3}{2}+\cos\thstar\right)\notag\\
 &=\frac18\left(\sin\thstar+\sqrt3\cos\thstar\right)
  =\frac14\cos\left(\frac\pi6-\thstar\right).
\end{align}

Finally, substituting
$\sin\thstar=\sqrt3/2-(\sqrt3-1)\cos\thstar$
into $\sin^2\thstar+\cos^2\thstar=1$ yields
\[
 (5-2\sqrt3)\cos^2\thstar-(3-\sqrt3)\cos\thstar-\frac14=0.
\]
Its positive root is \eqref{eq:radical}.
\end{proof}

Numerically, $\thstar\approx0.1417963414$ radians
($8.1243319152^\circ$) and $\cos\thstar\approx0.9899637316$.

\begin{proposition}[Exact angular minimization]\label{prop:angular}
For all real $\phi,\psi$,
\begin{equation}\label{eq:global}
 M(\phi,\psi)\ge\Astar.
\end{equation}
Equality holds exactly for the angular classes
\begin{equation}\label{eq:angularclasses}
 (\phi,\psi)\equiv(\thstar,\thstar)
 \quad\text{or}\quad(-\thstar,-\thstar)
 \pmod{(\pi,\pi/3)}.
\end{equation}
\end{proposition}
\begin{proof}
The function $M$ is invariant under
$\phi\mapsto\phi+\pi$, $\psi\mapsto\psi+\pi/3$, and
$(\phi,\psi)\mapsto(-\phi,-\psi)$. We therefore choose representatives,
retaining the letters $\phi,\psi$, such that
\begin{equation}\label{eq:reduced}
 0\le\phi\le\frac\pi2,\qquad
 -\frac\pi6\le\psi\le\frac\pi6.
\end{equation}
This is a symmetry reduction of the \emph{angular bound}. The triangle
itself has period $2\pi/3$, not $\pi/3$.

On this domain,
\[
 g(\psi)=\frac14\cos\left(\frac\pi6-|\psi|\right),
\]
and the two estimates we particularly need are
\begin{align}
 f(\phi,\psi)&\ge
 \frac18\cos\left(\frac\pi6-\delta(\phi-\psi)\right)
 +\frac18\cos\phi,\label{eq:branch1}\\
 f(\phi,\psi)&\ge\frac14\sin\phi+\frac18\cos\phi.
 \label{eq:branch2}
\end{align}
Suppose that $M(\phi,\psi)\le\Astar$. We constrain the angles in
five steps.

\medskip\noindent\emph{Step 1: $|\psi|\le\thstar$.}
Since $g$ increases strictly with $|\psi|$ on the reduced domain and
$g(\thstar)=\Astar$, the inequality $g(\psi)\le\Astar$ gives the claim.

\medskip\noindent\emph{Step 2: $\phi\ge\thstar$.}
Because $0\le\delta(\phi-\psi)\le\pi/6$, equation
\eqref{eq:branch1} implies
\[
 f(\phi,\psi)\ge\frac{\sqrt3}{16}+\frac18\cos\phi.
\]
Consequently $\cos\phi\le\cos\thstar$, so $\phi\ge\thstar$.

\medskip\noindent\emph{Step 3: $\phi<\pi/6$.}
The right side of \eqref{eq:branch2} equals
\[
 \frac{\sqrt5}{8}\sin\left(\phi+\arctan\frac12\right).
\]
It is a positive, strictly concave sine on $[\pi/6,\pi/2]$;
its minimum on this interval occurs at an endpoint. The endpoint values
are
\[
 \frac{1+\sqrt3/2}{8}>\Astar,
 \qquad\frac14>\Astar.
\]
Thus no $\phi\ge\pi/6$ can satisfy our assumption.

\medskip\noindent\emph{Step 4: $\phi=\thstar$.}
We now have $\thstar\le\phi<\pi/6$ and $|\psi|\le\thstar$.
In particular,
\[
 0\le\phi-\thstar\le\phi-\psi\le\phi+\thstar<\frac\pi3.
\]
Moreover, since $2\phi<\pi/3$,
\[
 \frac\pi3-(\phi-\psi)
 \ge\frac\pi3-\phi-\thstar>\phi-\thstar.
\]
It follows that
\[
 \delta(\phi-\psi)
 =\min\left\{\phi-\psi,\frac\pi3-(\phi-\psi)\right\}
 \ge\phi-\thstar.
\]
Using \eqref{eq:branch1} and the sum-to-product identity, we obtain
\begin{align}\label{eq:sumproduct}
 f(\phi,\psi)
 &\ge\frac18\left[\cos\left(\frac\pi6+\thstar-\phi\right)
                        +\cos\phi\right]\notag\\
 &=\frac14\cos\left(\frac{\pi/6+\thstar}{2}\right)
        \cos\left(\phi-\frac{\pi/6+\thstar}{2}\right).
\end{align}
For $\thstar\le\phi\le\pi/6$, the last factor has its minimum
exactly at the two endpoints, and is strictly larger in the interior.
The endpoint value in \eqref{eq:sumproduct} is
\[
 \frac18\left(\cos\frac\pi6+\cos\thstar\right)=\Astar.
\]
As $\phi<\pi/6$ and $f(\phi,\psi)\le\Astar$, we conclude
$\phi=\thstar$.

\medskip\noindent\emph{Step 5: $\psi=\thstar$.}
With $\phi=\thstar$, equation \eqref{eq:branch1} gives
\[
 \Astar\ge f(\thstar,\psi)
 \ge\frac18\cos\left(\frac\pi6-\delta(\thstar-\psi)\right)
             +\frac18\cos\thstar
 \ge\Astar.
\]
Equality forces $\delta(\thstar-\psi)=0$; the restrictions
$|\psi|\le\thstar<\pi/6$ then give $\psi=\thstar$.

Conversely, at $(\phi,\psi)=(\thstar,\thstar)$,
\eqref{eq:strictangle} shows that the triangle and $L$ realize
respectively the first and second maxima in \eqref{eq:f}. Hence
\[
 f(\thstar,\thstar)=\frac{\sqrt3}{16}+\frac18\cos\thstar
 =g(\thstar)=\Astar.
\]
Restoring the symmetries of the angular bound proves
\eqref{eq:angularclasses}.
\end{proof}

Thus the minimizer is not assumed to lie on the diagonal: the
constraints from $g$ and $f$ force both angles to be $\thstar$.
We next determine when the area bound is attained.

\subsection{Equality and the minimizing configuration}\label{subsec:rigidity}

Suppose $A_L(T,R)=\Astar$. By Proposition~\ref{prop:angular}, we may
first consider $\phi=\psi=\thstar$; the remaining angular classes
will be restored after the equality argument.
At the candidate angles, $f(\thstar,\thstar)=g(\thstar)=\Astar$,
so equality in area forces equality in both bounds and in every
intermediate inequality used to obtain them.
We use coordinates $(u,v)$ centered at $T_1$ in the orthonormal frame
$(e_{\thstar},e_{\thstar}^\perp)$. In this frame,
\begin{equation}\label{eq:frame}
 T_1=(0,0),\quad T_2=(\tfrac12,0),\quad
 T_3=(\tfrac14,\tfrac{\sqrt3}{4}),\quad
 L_2-L_1=(\cos\thstar,-\sin\thstar).
\end{equation}

\begin{proposition}[Rigidity of the equality configuration]\label{prop:rigidity}
If $\phi=\psi=\thstar$ and $A_L(T,R)=\Astar$, then
\begin{equation}\label{eq:rigidconfiguration}
 L_2=T_1+\lstar e_{\thstar},\qquad
 \lstar=\frac{5+\sqrt3}{8},
 \qquad R_1=T_1,\quad R_2=T_2.
\end{equation}
The other rectangle vertices are
$R_3=T_2+\tfrac14e_{\thstar}^\perp$ and
$R_4=T_1+\tfrac14e_{\thstar}^\perp$.
Conversely, these placements attain area $\Astar$.
\end{proposition}
\begin{proof}
\emph{Step 1: Equality fixes the hull and two widths.}
Put $K=\conv(L\cup T\cup R)$. The extreme vertical triangle vertices (in the original frame with
$L$ horizontal) are $T_1$ and $T_3$: indeed,
$y(T_2)-y(T_1)=\frac12\sin\thstar>0$ and
$y(T_3)-y(T_2)=\frac14(\sqrt3\cos\thstar-\sin\thstar)>0$.
Equality in Lemma~\ref{lem:bounds}(b) therefore yields
\begin{equation}\label{eq:forcedhull}
 K=\conv\{L_1,T_1,L_2,T_3\}.
\end{equation}
The relevant branches of the weighted-width estimate are strictly
active, since
\[
 w_T(e_{\thstar}^\perp)=\frac{\sqrt3}{4}
   >\sin\thstar=w_L(e_{\thstar}^\perp),\qquad
 w_L(e_{\thstar})=\cos\thstar>\frac12=w_T(e_{\thstar}).
\]
Since the two coefficients in \eqref{eq:rectanglewidth} are positive,
equality in the weighted-width estimate forces equality in each width.
Thus
\begin{equation}\label{eq:twowidths}
 w_K(e_{\thstar}^\perp)=\frac{\sqrt3}{4},\qquad
 w_K(e_{\thstar})=\cos\thstar.
\end{equation}
Finally, Lemma~\ref{lem:contacts} implies that $R$ meets the
supporting line of every edge of $K$.

\medskip\noindent\emph{Step 2: $L_2$ lies on the extended triangle base.}
Write $L_2=(\lambda,\mu)$ in the frame \eqref{eq:frame}; then
$L_1=(\lambda-\cos\thstar,\mu+\sin\thstar)$.
The first width equality in \eqref{eq:twowidths} places $K$ in the
horizontal strip $0\le v\le\sqrt3/4$, so $\mu\ge0$.
If $\mu>0$, then $L_1,L_2,T_3$ are all strictly above the
triangle base line $v=0$. By \eqref{eq:forcedhull}, the only point of
$K$ on this line would be $T_1$, contradicting $T_2\in K$.
Thus $\mu=0$.

The second width equality places the horizontal projections of the
triangle inside the interval from $L_1$ to $L_2$, of length
$\cos\thstar$. Consequently,
\begin{equation}\label{eq:lambda-range}
 L_1=(\lambda-\cos\thstar,\sin\thstar),\quad
 L_2=(\lambda,0),\qquad
 \frac12\le\lambda\le\cos\thstar.
\end{equation}
In particular, $T_2\in\overline{T_1L_2}$.
Since $0<\sin\thstar<\sqrt3/4$ and
$1/2\le\lambda\le\cos\thstar$, the points
$L_1,T_1,L_2,T_3$ form a strictly convex quadrilateral in that order.
For example, its four successive oriented turns are
\[
 \lambda\sin\thstar,\quad
 \lambda\frac{\sqrt3}{4},\quad
 \frac{\sqrt3}{4}\cos\thstar
   -(\lambda-\tfrac14)\sin\thstar,\quad
 \frac14\sin\thstar
   +(\cos\thstar-\lambda)\frac{\sqrt3}{4},
\]
all strictly positive. Thus each of its four sides has a supporting line.
Figure~\ref{fig:hull} shows the strip and the four-point hull.

\begin{figure}[htbp]
\centering
\begin{tikzpicture}[scale=5.7,line cap=round,line join=round]
 \geomfigcoords
 \fill[blue!9] (Lone)--(Tone)--(Ltwo)--(Tthree)--cycle;
 \draw[very thick,blue!70!black] (Lone)--(Tone)--(Ltwo)--(Tthree)--cycle;
 \fill[orange!18] (Tone)--(Ttwo)--(Tthree)--cycle;
 \draw[thick,orange!80!black] (Tone)--(Ttwo)--(Tthree)--cycle;
 \draw[ultra thick] (Lone)--(Ltwo);
 \draw[dashed,gray] (-.28,0)--(.95,0) (-.28,{sqrt(3)/4})--(.65,{sqrt(3)/4});
 \draw[<->] (-.235,0)--node[left,font=\scriptsize]{$\sqrt3/4$}(-.235,{sqrt(3)/4});
 \foreach \p in {Lone,Ltwo,Tone,Ttwo,Tthree} \fill (\p) circle (.008);
 \node[left,font=\small] at (Lone) {$L_1$};
 \node[below right,font=\small] at (Ltwo) {$L_2$};
 \node[below left,font=\small] at (Tone) {$T_1$};
 \node[below,font=\small] at (Ttwo) {$T_2$};
 \node[above,font=\small] at (Tthree) {$T_3$};
 \node[font=\scriptsize,blue!70!black] at (.72,.32) {$K$};
\end{tikzpicture}
\caption{The hull forced by equality. The $e_{\thstar}^\perp$-width
places $K$ in the strip between the two dashed lines. Since the base
contains both $T_1$ and $T_2$, the four-point hull forces $L_2$ onto
the lower line. The drawing shows the final position; the distance
$|T_1L_2|=\lambda$ is not yet known at this step.}
\label{fig:hull}
\end{figure}
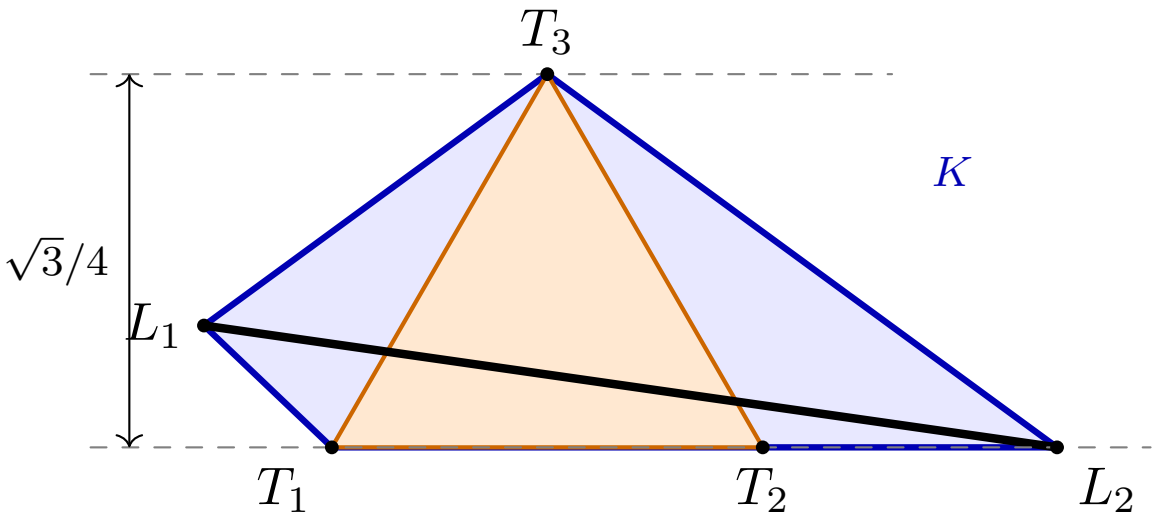

\medskip\noindent\emph{Step 3: Two contacts force fusion.}
Since the rectangle is parallel to the triangle base, write its lower-left
corner as $R_1=(\xi,\eta)$ in the frame, with horizontal and vertical sides.
The supporting line through $\overline{T_1L_2}$ is $v=0$.
Since $R\subseteq K$ and must touch this line, $\eta=0$; hence the lower
edge of $R$ lies on $\overline{T_1L_2}$ and $\xi\ge0$.

The adjacent supporting line $\overline{L_1T_1}$ has equation
\begin{equation}\label{eq:leftline}
 \sin\thstar\,u+(\cos\thstar-\lambda)v=0,
\end{equation}
with $K$ on the nonnegative side.
Both coefficients are nonnegative, and the first is strictly positive.
For points of $R$ (where $u\ge\xi$ and $v\ge0$), the smallest value
of the left side is $\xi\sin\thstar$. Contact therefore forces $\xi=0$.
Thus $R_1=T_1$. As the long sides have the same length $1/2$,
we also have $R_2=T_2$.

\medskip\noindent\emph{Step 4: The third contact fixes $L_2$.}
After fusion,
\[
 R_3=(\tfrac12,\tfrac14),\qquad R_4=(0,\tfrac14).
\]
The edge $\overline{L_2T_3}$ slopes upward to the left, with
$L_2=(\lambda,0)$ and $T_3=(1/4,\sqrt3/4)$.
For a horizontal rectangle placed below this supporting line,
its upper-right vertex $R_3$ is the supporting corner: the edge has
equation
\[
 \frac{\sqrt3}{4}u+(\lambda-\tfrac14)v
 =\frac{\sqrt3}{4}\lambda,
\]
whose coefficients are positive. Thus $R_3$ is the unique corner
of $R$ that can meet this supporting line, so mixed-area equality
places $R_3$ on the line. Since $R_3\in K$, it lies on the
supporting edge $\overline{L_2T_3}$.
By similar triangles,
\[
 \frac{\lambda-\frac12}{\lambda-\frac14}
 =\frac{\frac14}{\frac{\sqrt3}{4}}=\frac1{\sqrt3}.
\]
Solving gives
\begin{equation}\label{eq:lambda}
 \lambda=\lstar:=\frac{5+\sqrt3}{8},\qquad
 \frac12<\lstar<\frac{\sqrt3}{2}<\cos\thstar.
\end{equation}
This determines all translations.

\medskip\noindent\emph{Step 5: The fourth contact and attainment.}
We verify that the determined configuration exists and attains the bound;
this is necessary because the preceding steps gave only conditions for
equality. Construct $T,L,R$ with the coordinates above and
$\lambda=\lstar$, and set
\[
 K_0=\conv\{L_1,T_1,L_2,T_3\}.
\]
The remaining corner is $R_4=(0,1/4)$. The line through $R_4$ and
$T_3=(1/4,\sqrt3/4)$ has equation
\[
 v=(\sqrt3-1)u+\frac14.
\]
It contains $L_1=(\lstar-\cos\thstar,\sin\thstar)$, because
\begin{equation}\label{eq:lastcontact}
 \sin\thstar+(\sqrt3-1)\cos\thstar
 =\frac{\sqrt3}{2}
 =\frac14+(\sqrt3-1)\lstar.
\end{equation}
Therefore $R_4\in\overline{T_3L_1}$. The inequalities
$\lstar<\cos\thstar$, $\frac12<\lstar$, and
$\frac14<\frac{\sqrt3}{4}$ ensure that
\[
 T_2\in\overline{T_1L_2},\qquad
 R_3\in\overline{L_2T_3},\qquad
 R_4\in\overline{T_3L_1},
\]
with each point strictly between the endpoints of its segment.
The four vertices of $R$ therefore belong to $K_0$, so
$R\subseteq K_0$. The triangle $T$ also lies in $K_0$, and the
four defining vertices of $K_0$ belong to $L\cup T$. Consequently
\[
 \conv(L\cup T\cup R)=K_0.
\]
By Step~2, the strictly convex quadrilateral $K_0$ has cyclic vertex
order $L_1,T_1,L_2,T_3$. Hence $L=\overline{L_1L_2}$ is its diagonal,
with $T_1$ and $T_3$ on opposite sides of the line of $L$.
The diagonal divides $K_0$ into two triangles with common base of
length one. Thus
\[
 \area(K_0)=\frac12\bigl(y(T_3)-y(T_1)\bigr)
 =\frac18\left(\sin\thstar+\sqrt3\cos\thstar\right)=\Astar
\]
by \eqref{eq:intermediate}. This proves attainment and rigidity.
\end{proof}

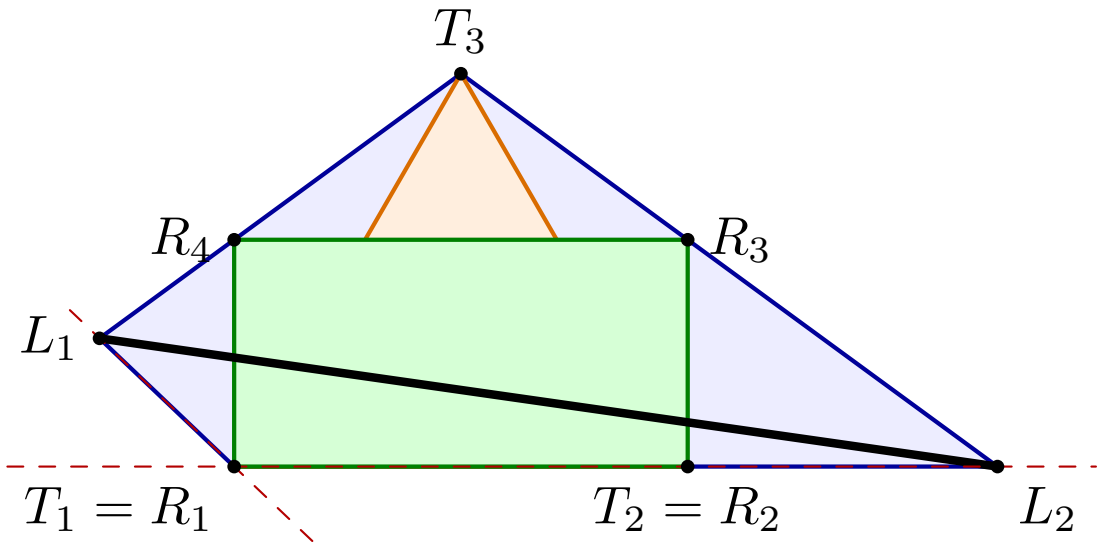
\begin{figure}[htbp]
\centering
\begin{tikzpicture}[scale=6.0,line cap=round,line join=round]
 \geomfigcoords
 \fill[blue!7] (Lone)--(Tone)--(Ltwo)--(Tthree)--cycle;
 \draw[thick,blue!60!black] (Lone)--(Tone)--(Ltwo)--(Tthree)--cycle;
 \fill[orange!13] (Tone)--(Ttwo)--(Tthree)--cycle;
 \draw[thick,orange!85!black] (Tone)--(Ttwo)--(Tthree)--cycle;
 \fill[green!16] (Tone)--(Ttwo)--(Rthree)--(Rfour)--cycle;
 \draw[thick,green!50!black] (Tone)--(Ttwo)--(Rthree)--(Rfour)--cycle;
 \draw[ultra thick] (Lone)--(Ltwo);
 \draw[dashed,red!70!black] (-.25,0)--(.95,0);
 \draw[dashed,red!70!black] ($(Lone)!-.22!(Tone)$)--($(Lone)!1.6!(Tone)$);
 \foreach \p in {Lone,Ltwo,Tone,Ttwo,Tthree,Rthree,Rfour} \fill (\p) circle (.0075);
 \node[left,font=\small] at (Lone) {$L_1$};
 \node[below right,font=\small] at (Ltwo) {$L_2$};
 \node[below left,font=\small] at (Tone) {$T_1=R_1$};
 \node[below,font=\small] at (Ttwo) {$T_2=R_2$};
 \node[above,font=\small] at (Tthree) {$T_3$};
 \node[right,font=\small] at (Rthree) {$R_3$};
 \node[left,font=\small] at (Rfour) {$R_4$};
\end{tikzpicture}
\caption{The first two support contacts (dashed lines) force the common
vertex $R_1=T_1$ and hence the common base $\overline{R_1R_2}=
\overline{T_1T_2}$. The third contact, at $R_3$, determines
$|T_1L_2|$; the last contact, at $R_4$, is compatible by \eqref{eq:tie}.}
\label{fig:contacts}
\end{figure}

The supporting-line contacts are shown in Figure~\ref{fig:contacts}.

\begin{proof}[Proof of Theorem~\ref{thm:A}]
Propositions~\ref{prop:screen} and~\ref{prop:angular} show that
$A_L(T,R)\ge\Astar$ for every placement. Proposition~\ref{prop:rigidity}
constructs one configuration attaining $\Astar$ and proves its uniqueness
at $(\phi,\psi)=(\thstar,\thstar)$.

To classify the remaining cases, the physical angular periods are
$(\pi,2\pi/3)$, whereas the angular bound uses $(\pi,\pi/3)$.
Thus \eqref{eq:angularclasses} lifts to four physical angle pairs:
\[
 (\thstar,\thstar),\quad
 (\thstar,\thstar+\tfrac\pi3),\quad
 (\pi-\thstar,\tfrac\pi3-\thstar),\quad
 (\pi-\thstar,\tfrac{2\pi}3-\thstar).
\]
They are carried into one another by the four isometries preserving
$L=\overline{L_1L_2}$ setwise:
\begin{align*}
 \mathrm{id}(x,y)&=(x,y),&
 \sigma_{\parallel}(x,y)&=(x,-y),\\
 \sigma_{\perp}(x,y)&=(1-x,y),&
 \rho_{\pi}(x,y)&=(1-x,-y).
\end{align*}
The maps are respectively the identity, reflection in the line of $L$,
reflection in its perpendicular bisector, and the half-turn about its
midpoint. On physical angle pairs modulo $(\pi,2\pi/3)$, the half-turn
adds $\pi/3$ to $\psi$, the reflection $\sigma_{\parallel}$ sends
$(\phi,\psi)$ to $(-\phi,\pi/3-\psi)$, and
$\sigma_{\perp}=\rho_\pi\circ\sigma_{\parallel}$ sends it to
$(-\phi,-\psi)$. Hence every equality configuration is congruent to
the unique placement in Proposition~\ref{prop:rigidity}. The four
normalized angle pairs are distinct since $0<\thstar<\pi/6$.
\end{proof}

Figure~\ref{fig:final} shows the supporting-line contacts of this
placement. There are seven distinct points among the nine labeled body
vertices; the two coincidences are $T_1=R_1$ and $T_2=R_2$.
All seven points lie on the boundary of the strictly convex quadrilateral.
Its four edges contain, in order, the point sets
\[
 \{L_1,T_1\},\qquad \{T_1,T_2,L_2\},\qquad
 \{L_2,R_3,T_3\},\qquad \{T_3,R_4,L_1\}.
\]
These are precisely the three triples of distinct collinear body vertices:
a line through three distinct boundary points of a convex polygon must
be a supporting line (a line meeting its interior has at most two boundary
points). The displayed edge incidences exhaust the supporting lines
containing three of our points. This description follows from
Proposition~\ref{prop:rigidity}.

\begin{remark}\label{rem:provenance}
The proof of Theorem~\ref{thm:A} is entirely analytic. In particular,
the final supporting-line contact is supplied exactly by the
balancing identity \eqref{eq:lastcontact}.
\end{remark}

We retain the fixed segment $L$, the directions $e_\alpha$, the folded
angle $\delta$, and the height bound $g(\psi)$ in the next two sections.

\section{The rectangular-worm family}\label{sec:alpha}

For $1/3\le a<1$, put $b=(1-a)/2$ and let $R(a)$ be a rectangle
with side lengths $a,b$. It is the convex hull of the unit polygonal
worm formed by three consecutive sides of the rectangle, of lengths
$b,a,b$. The case $a=1/2$ gives the rectangle of Theorem~\ref{thm:A},
and $a=1/3$ gives a square.

We retain the segment $L=\overline{L_1L_2}$ and the triangle labels
of Section~\ref{sec:A}. Let $\phi$ be the direction of a side of
length $a$ of $R(a)$, and label its vertices counterclockwise so that
\[
 R_2(a)-R_1(a)=a e_\phi,\qquad
 R_4(a)-R_1(a)=b e_\phi^\perp,\qquad
 R_3(a)=R_2(a)+R_4(a)-R_1(a).
\]
As before, the triangle direction $\psi$ is taken modulo $2\pi/3$.
For $a>1/3$, the rectangle direction $\phi$ is taken modulo $\pi$,
and for $a=1/3$ it is taken modulo $\pi/2$. Write
\[
 A_L(T,R(a))=\area\bigl(\conv(L\cup T\cup R(a))\bigr),
 \qquad m(a)=\min A_L(T,R(a)).
\]

We determine $m(a)$ for $a$ in an interval $[a_c,1)$ containing
$1/2$. We use the angular lower bound from Section~\ref{sec:A}
with coefficients depending on $a$. Throughout this interval a
placement with parallel triangle and rectangle sides has hull area
equal to the minimum of the angular bound.

\subsection{The angular bound and balancing angle}

The height estimate in Proposition~\ref{prop:screen} gives
$\area(K)\ge g(\psi)$, where $K=\conv(L\cup T\cup R(a))$.
For the other bound, Lemma~\ref{lem:bounds}(a) gives
\[
 \area(K)\ge V(K,R(a))
 =\frac a2w_K(e_\phi^\perp)+\frac b2w_K(e_\phi).
\]
As in the proof of Proposition~\ref{prop:screen}, the larger of the
widths of $L$ and $T$ in each direction is bounded by the corresponding
width of $K$. Using \eqref{eq:lwalpha}, \eqref{eq:fold}, and \eqref{eq:tw},
we define
\begin{align}
 f_a(\phi,\psi)
 &=\frac a2\max\left\{|\sin\phi|,
       \frac12\cos\left(\frac\pi6-\delta(\phi-\psi)\right)\right\}
       \notag\\
 &\quad+\frac b2\max\left\{|\cos\phi|,
       \frac12\cos\delta(\phi-\psi)\right\},\label{al-fa}\\
 M_a(\phi,\psi)&=\max\{f_a(\phi,\psi),g(\psi)\}.\label{al-Ma}
\end{align}

\begin{proposition}\label{prop:al-twoangle}
Every placement with directions $(\phi,\psi)$ satisfies
$A_L(T,R(a))\ge M_a(\phi,\psi)$. At $a=1/2$ we have
$f_{1/2}=f$ and $M_{1/2}=M$.
\end{proposition}

We first consider $\phi=\psi=x$ for $x\ge0$ sufficiently small.
In \eqref{al-fa}, the width of $T$ then attains the first maximum,
and the width of $L$ attains the second. Equating $f_a(x,x)$
and $g(x)$ gives
\begin{equation}\label{al-A1}
 \frac14\cos\left(\frac\pi6-x\right)
 =\frac{\sqrt3 a}{8}+\frac b2\cos x.
\end{equation}
\begin{lemma}\label{lem:al-closed}\label{lem:al-ineq}
For each $a\in[1/3,1)$, equation \eqref{al-A1} has a unique
solution $\theta_*(a)$ in $(0,\pi/6)$. The angle is strictly
decreasing in $a$ and satisfies
\begin{equation}\label{al-angle-range}
 0<\theta_*(a)<\pi/12.
\end{equation}
\end{lemma}
\begin{proof}
Multiplying \eqref{al-A1} by eight, we obtain the equivalent equation
\begin{equation}\label{al-balance-expanded}
 2\cos(\pi/6-x)-2(1-a)\cos x=\sqrt3 a.
\end{equation}
On $[0,\pi/6]$, $\cos(\pi/6-x)$ is strictly increasing and
$\cos x$ is strictly decreasing, so the left side is strictly increasing.
The left side minus $\sqrt3 a$ equals
$-(2-\sqrt3)(1-a)<0$ at $x=0$ and
$a(2\cos(\pi/12)-\sqrt3)>0$ at $x=\pi/12$.
This proves existence, uniqueness, and \eqref{al-angle-range}.

The derivative of the left side with respect to $x$ is positive
at $x=\theta_*(a)$, so we may differentiate
\eqref{al-balance-expanded} implicitly to obtain
\[
 \bigl(2\sin(\pi/6-\theta_*(a))
       +2(1-a)\sin\theta_*(a)\bigr)\theta_*'(a)
 =\sqrt3-2\cos\theta_*(a).
\]
Since $\cos\theta_*(a)>\sqrt3/2$, this gives $\theta_*'(a)<0$.
At $a=1/2$, equation \eqref{al-A1} is equivalent to \eqref{eq:tie},
recovering the angle of Section~\ref{sec:A}.
\end{proof}

The common value in \eqref{al-A1} at $x=\theta_*(a)$ is
\begin{equation}\label{al-value}
 A_*(a)=\frac14\cos\left(\frac\pi6-\theta_*(a)\right)
       =\frac{\sqrt3 a}{8}+\frac b2\cos\theta_*(a).
\end{equation}
Since $x\mapsto\frac14\cos(\pi/6-x)$ is strictly increasing
on $(0,\pi/6)$, the value $A_*(a)$ is strictly decreasing in $a$.

For $\phi=\psi=\theta_*(a)$, the folded angle is zero. By
\eqref{al-angle-range}, $\sin\theta_*(a)<\sqrt3/4$ and
$\cos\theta_*(a)>1/2$. Thus the two maxima in \eqref{al-fa}
equal $\sqrt3/4$ and $\cos\theta_*(a)$, respectively, and
\begin{equation}\label{al-diagonal}
 f_a(\theta_*(a),\theta_*(a))
 =g(\theta_*(a))
 =M_a(\theta_*(a),\theta_*(a))=A_*(a).
\end{equation}
In particular, $A_*(1/2)=A_*$.

For numerical evaluation of $\theta_*(a)$, the balancing equation gives
\begin{equation}\label{al-angle-formula}
 \cos\theta_*(a)=
 \frac{\sqrt3 a(\sqrt3-4b)+
       \sqrt{1+(\sqrt3-4b)^2-3a^2}}
      {1+(\sqrt3-4b)^2}.
\end{equation}
Indeed, writing the balance as
$\sin\theta_*(a)+(\sqrt3-4b)\cos\theta_*(a)=\sqrt3 a$
and using the unit-circle equation gives a quadratic. At the
required root,
\[
 \bigl(1+(\sqrt3-4b)^2\bigr)\cos\theta_*(a)
 -\sqrt3 a(\sqrt3-4b)
 =\cos\theta_*(a)-(\sqrt3-4b)\sin\theta_*(a)>0.
\]
The last expression equals
$2\sin(\pi/6-\theta_*(a))+2(1-a)\sin\theta_*(a)>0$.
This selects the positive square-root branch.

\subsection{The analytic threshold}

To determine for which $a$ the angular bound has minimum $A_*(a)$,
we use two lower bounds for $f_a$. For $0\le\phi\le\pi/2$, taking
the widths of $L$ in both maxima in \eqref{al-fa} gives $B_a(\phi)$.
At $\psi=\theta_*(a)$ and $\theta_*(a)\le\phi\le\pi/6$, taking
the width of $T$ in the first maximum and that of $L$ in the second
gives $G_a(\phi)$. These bounds are
\begin{align}
 B_a(\phi)&=\frac a2\sin\phi+\frac b2\cos\phi,\label{al-B}\\
 G_a(\phi)&=\frac a4\cos\left(\frac\pi6+\theta_*(a)-\phi\right)
                   +\frac b2\cos\phi.\label{al-G}
\end{align}

\begin{lemma}[The crossing angle]\label{lem:al-crossing}
For each $a\in[1/3,1)$, the functions $B_a$ and $G_a$ have a
unique crossing $\phi_\times(a)\in(\theta_*(a),\pi/6)$.
The angle $\phi_\times(a)$ is strictly increasing in $a$ and
satisfies $\tan\phi_\times(a)>1/2$.
On $[\theta_*(a),\pi/6]$, we have $G_a>B_a$ before the crossing
and $B_a>G_a$ afterward.
\end{lemma}
\begin{proof}
Put $s=\pi/6+\theta_*(a)$. The equation $B_a(\phi)=G_a(\phi)$
reduces to $2\sin\phi=\cos(s-\phi)$. On $(0,\pi/2)$, expanding
the cosine and dividing by $\cos\phi$ gives
$\tan\phi=\cos s/(2-\sin s)$. The right side is positive,
so this determines a unique angle $\phi_\times(a)\in(0,\pi/2)$,
with
\begin{equation}\label{al-crossing-formula}
 \tan\phi_\times(a)=\frac{\cos s}{2-\sin s}.
\end{equation}
The quotient is strictly decreasing for $s\in(\pi/6,\pi/4)$,
with derivative $(1-2\sin s)/(2-\sin s)^2<0$. At $s=\pi/6$ it equals
$\tan(\pi/6)$, and at $s=\pi/4$ it equals
$1/(2\sqrt2-1)>1/2$. Since $\tan\theta_*(a)<\tan(\pi/12)<1/2$,
the crossing lies in $(\theta_*(a),\pi/6)$.
As $\theta_*'(a)<0$, \eqref{al-crossing-formula} also gives
$\phi_\times'(a)>0$.

Finally, expanding the cosine in \eqref{al-G} gives
\[
 G_a(\phi)-B_a(\phi)
 =\frac a4(2-\sin s)\cos\phi\,
       \bigl(\tan\phi_\times(a)-\tan\phi\bigr).
\]
The prefactor is positive on $[\theta_*(a),\pi/6]$, so the
ordering follows from the strict increase of tangent.
\end{proof}

We next compare the common value of $B_a$ and $G_a$ at
$\phi_\times(a)$ with $A_*(a)$.

\begin{proposition}\label{prop:al-threshold}
There exists a unique $a_c\in[1/3,1)$ satisfying
\begin{equation}\label{al-threshold-equation}
 B_{a_c}(\phi_\times(a_c))=A_*(a_c).
\end{equation}
It satisfies
\begin{equation}\label{al-threshold-bounds}
 \frac{15}{32}<a_c<\frac12,\qquad a_c\approx0.4953575706.
\end{equation}
The difference $B_a(\phi_\times(a))-A_*(a)$ has positive derivative
on $[1/3,1)$, with the derivative at $1/3$ taken from the right.
It is negative for $a<a_c$ and positive for $a>a_c$.
\end{proposition}
\begin{proof}
On $[0,\pi/6]$,
\begin{equation}\label{al-B-increasing}
 B_a'(\phi)=\frac a2\cos\phi-\frac b2\sin\phi
 \ge\frac{\sqrt3 a-b}{4}>0.
\end{equation}
At the crossing, Lemma~\ref{lem:al-crossing} gives
$\tan\phi_\times(a)>1/2$ and $\phi_\times'(a)>0$. Hence
\[
 \frac{d}{da}B_a(\phi_\times(a))
 =\frac{2\sin\phi_\times(a)-\cos\phi_\times(a)}4
   +B_a'(\phi_\times(a))\phi_\times'(a)>0.
\]
Since \eqref{al-value} and $\theta_*'(a)<0$ give $A_*'(a)<0$,
the difference has positive derivative.

At $a=15/32$, we bound the crossing value from above by $B_a(\pi/6)$,
using $\phi_\times(a)<\pi/6$ and the increase of $B_a$.
At this parameter,
\[
 B_a(\pi/6)-A_*(a)
 =\frac{15+\sqrt3-17\cos\theta_*(a)}{128}.
\]
Thus it is enough to prove $\cos\theta_*(15/32)>63/64$, since
$15+\sqrt3<15+26/15<17(63/64)$. Take $x=\arccos(63/64)\in(0,\pi/6)$,
so $\cos x=63/64$ and $\sin x=\sqrt{127}/64$. At this angle and
$a=15/32$, the left side of \eqref{al-balance-expanded} minus $\sqrt3 a$ is
\[
 \frac{16\sqrt{127}+528\sqrt3-1071}{1024}>0,
\]
using $\sqrt{127}>11$ and $\sqrt3>17/10$.
By strict increase of the left side of \eqref{al-balance-expanded},
$\theta_*(15/32)<\arccos(63/64)$, as required.

At $a=1/2$, the coefficients $a/4$ and $b/2$ in \eqref{al-G}
are equal. At the two endpoints the cosine factors interchange,
so $G_a(\theta_*(a))=G_a(\pi/6)=A_*(a)$. Since $G_a''=-G_a<0$
on this interval, strict concavity gives
$B_a(\phi_\times(a))=G_a(\phi_\times(a))>A_*(a)$.

The intermediate value theorem gives a zero in $(15/32,1/2)$.
Strict increase gives uniqueness on $[1/3,1)$ and the stated signs.
Bisection using \eqref{al-angle-formula} and \eqref{al-crossing-formula}
gives the decimal approximation.
\end{proof}

\subsection{Global angular minimization}

As in the proof of Proposition~\ref{prop:angular}, $M_a$ has periods
$\pi$ in $\phi$ and $\pi/3$ in $\psi$ and is invariant under
simultaneous sign reversal. To minimize $M_a$, it therefore suffices
to take $0\le\phi\le\pi/2$ and $|\psi|\le\pi/6$. Taking the triangle
width in the first maximum of \eqref{al-fa} and the segment width
in the second gives
\begin{equation}\label{al-lb}
 f_a(\phi,\psi)\ge
 \frac a4\cos\left(\frac\pi6-\delta(\phi-\psi)\right)
       +\frac b2\cos\phi .
\end{equation}
Using the two segment widths gives the separate bound
\begin{equation}\label{al-lb-segment}
 f_a(\phi,\psi)\ge B_a(\phi).
\end{equation}

\begin{proposition}\label{cor:al-angular}
For $a_c\le a<1$, the minimum of $M_a$ is $A_*(a)$.
On the reduced domain above, equality occurs at
$(\theta_*(a),\theta_*(a))$ for all such $a$, and at the additional
pair $(\phi_\times(a_c),\theta_*(a_c))$ only when $a=a_c$.
\end{proposition}
\begin{proof}
Fix $a\in[a_c,1)$, write $\theta=\theta_*(a)$, and suppose
$M_a(\phi,\psi)\le A_*(a)$ in the reduced domain.

\smallskip\noindent
\emph{Step 1. Restrict the triangle direction.}
The height term is
$g(\psi)=\tfrac14\cos(\pi/6-|\psi|)$, which is strictly
increasing in $|\psi|\in[0,\pi/6]$. Since
$g(\psi)\le A_*(a)=g(\theta)$, we obtain $|\psi|\le\theta$.

\smallskip\noindent
\emph{Step 2. Restrict the rectangle direction.}
The cosine in \eqref{al-lb} is at least $\sqrt3/2$, so
\[
 \frac{a\sqrt3}{8}+\frac b2\cos\phi
 \le f_a(\phi,\psi)\le A_*(a)
 =\frac{a\sqrt3}{8}+\frac b2\cos\theta.
\]
As $b>0$, this gives $\phi\ge\theta$.

To exclude $[\pi/6,\pi/2]$, we use \eqref{al-lb-segment} and the
concavity of $B_a$. By \eqref{al-B-increasing} and
Proposition~\ref{prop:al-threshold},
\[
 B_a(\pi/6)>B_a(\phi_\times(a))\ge A_*(a).
\]
At the other endpoint, \eqref{al-value} and $\cos\theta<1$ give
\[
 B_a(\pi/2)-A_*(a)=\frac a2-A_*(a)>
 \frac{(6-\sqrt3)a-2}{8}
 \ge\frac{26-15\sqrt3}{256}>0,
\]
since $a\ge a_c>15/32$. As $B_a''=-B_a<0$ on
$[\pi/6,\pi/2]$, concavity gives $B_a(\phi)>A_*(a)$ throughout
that interval. Equation \eqref{al-lb-segment} now gives
\begin{equation}\label{al-reduced-range}
 \theta\le\phi<\pi/6,\qquad |\psi|\le\theta.
\end{equation}

\smallskip\noindent
\emph{Step 3. Compare the two width contributions.}
By \eqref{al-reduced-range}, $0\le\phi-\psi<\pi/3$. The two distances
defining $\delta(\phi-\psi)$ are $\phi-\psi$ and $\pi/3-\phi+\psi$.
The first is at least $\phi-\theta$. The second satisfies
$\pi/3-\phi+\psi\ge\pi/3-\phi-\theta>\phi-\theta$, since $\phi<\pi/6$.
Hence
\begin{equation}\label{al-fold-comparison}
 \delta(\phi-\psi)=\min\{\phi-\psi,\pi/3-\phi+\psi\}\ge\phi-\theta.
\end{equation}
Since $x\mapsto\cos(\pi/6-x)$ is strictly increasing on $[0,\pi/6]$,
equations \eqref{al-lb} and \eqref{al-lb-segment} give
\[
 f_a(\phi,\psi)\ge\max\{G_a(\phi),B_a(\phi)\}.
\]

By Lemma~\ref{lem:al-crossing}, this maximum equals $G_a$
on $[\theta,\phi_\times(a)]$ and $B_a$ on $[\phi_\times(a),\pi/6]$.
On the first interval $G_a''=-G_a<0$. Its endpoint values are
$A_*(a)$ and $B_a(\phi_\times(a))$, and the latter is at least $A_*(a)$
by Proposition~\ref{prop:al-threshold}, with equality only at $a=a_c$.
Strict concavity thus excludes the interior. On the second interval
$B_a$ is strictly increasing by \eqref{al-B-increasing}, so it
exceeds $A_*(a)$ to the right of the crossing. Equality can therefore
occur only at $\phi=\theta$ or, when $a=a_c$, at $\phi=\phi_\times(a_c)$.

\smallskip\noindent
\emph{Step 4. Determine equality in the angular bound.}
At either remaining rectangle direction, $G_a(\phi)=A_*(a)$,
so $f_a(\phi,\psi)\le A_*(a)$ forces equality in $f_a\ge G_a$.
By strict increase of the triangle-width term in \eqref{al-lb}
with the folded angle, equality holds in \eqref{al-fold-comparison}.
The second distance is strictly larger than $\phi-\theta$, so
$\phi-\psi=\phi-\theta$ and $\psi=\theta$.

The diagonal pair gives equality by \eqref{al-diagonal}. To check
the second pair, observe that for every $a\in[1/3,1)$ and
$\theta_*(a)\le\phi\le\pi/6$, we have
$\delta(\phi-\theta_*(a))=\phi-\theta_*(a)$. Also
$\cos\phi\ge\sqrt3/2>1/2$, so at $\psi=\theta_*(a)$ the segment
gives the second maximum in \eqref{al-fa}. The first maximum gives
\begin{equation}\label{al-A6}
 f_a(\phi,\theta_*(a))=\max\{G_a(\phi),B_a(\phi)\}.
\end{equation}
At the second pair for $a=a_c$, both entries in \eqref{al-A6}
and $g(\theta_*(a_c))$ equal $A_*(a_c)$. This proves the equality
classification for $M_a$. Section~\ref{subsec:al-contacts}
establishes hull-area attainment at the diagonal pair. Attainment
at the second pair remains open.
\end{proof}

\subsection{Supporting-line contacts and attainment}\label{subsec:al-contacts}

We now determine the relative positions of the bodies at equality
when $\phi=\psi=\theta_*(a)$. As in Proposition~\ref{prop:rigidity},
the necessary supporting-line contacts will force the rectangle to
share the vertex $T_1$ and determine the distance from $T_1$ to $L_2$.
Set
\begin{equation}\label{al-lambda}
 \lambda_*(a)=\frac{\sqrt3 a-b}{\sqrt3-4b}.
\end{equation}
At $a=1/2$ this recovers the distance in \eqref{eq:lambda}.
We show that the contacts force the diagonal placement and that
it attains $A_*(a)$ for every $a\in[1/3,1)$.

\begin{proposition}\label{prop:al-equality}\label{prop:al-existence}
Let $1/3\le a<1$. Among placements with
$\phi=\psi=\theta_*(a)$, equality $A_L(T,R(a))=A_*(a)$ holds exactly for
the placement
\begin{equation}\label{al-placement}
 T_1=L_2-\lambda_*(a)e_{\theta_*(a)},\qquad R_1(a)=T_1,
\end{equation}
with the remaining vertices specified by the triangle and rectangle
directions. Denote this placement by $\widehat X(a)$.
Its hull is the strictly convex quadrilateral $L_1T_1L_2T_3$.
The points $T_2$ and $R_2(a)$ lie strictly between $T_1$ and $L_2$.
The points $R_3(a)$ and $R_4(a)$ lie in the relative interiors of
$\overline{L_2T_3}$ and $\overline{T_3L_1}$, respectively.
\end{proposition}
\begin{proof}
Write $\theta=\theta_*(a)$ and use coordinates $(u,v)$ with origin
$T_1$ and orthonormal basis $(e_\theta,e_\theta^\perp)$.
Suppose first that equality holds and put $K=\conv(L\cup T\cup R(a))$.
Then
\[
 T_1=(0,0),\quad T_2=(\tfrac12,0),\quad
 T_3=(\tfrac14,\tfrac{\sqrt3}{4}),\quad
 L_2=(\lambda,\mu),\quad
 L_1=(\lambda-\cos\theta,\mu+\sin\theta).
\]
Since $0<\theta<\pi/6$, the lowest and highest vertices of $T$ in
the original frame are $T_1,T_3$, by the same calculation as in
Step~1 of Proposition~\ref{prop:rigidity}. Equality in the height
bound $g(\theta)=A_*(a)$ therefore gives $K=\conv\{L_1,T_1,L_2,T_3\}$
by Lemma~\ref{lem:bounds}(b), applied to $L'=\overline{T_1T_3}$.

By \eqref{al-diagonal}, we also have equality throughout
\[
 A_*(a)=\area(K)\ge V(K,R(a))
 =\frac a2 w_K(e_\theta^\perp)+\frac b2 w_K(e_\theta)\ge A_*(a).
\]
The two coefficients are positive. The last inequality uses the
widths of $T$ and $L$, respectively, so equality gives
\[
 w_K(e_\theta^\perp)=\frac{\sqrt3}{4},\qquad
 w_K(e_\theta)=\cos\theta,
\]
and equality in the mixed-area bound gives contact with the
supporting line of every edge of $K$ by Lemma~\ref{lem:bounds}(a).

Since $T_1$ and $T_3$ realize the first width, $K$ lies in
$0\le v\le\sqrt3/4$, so $\mu\ge0$.
If $\mu>0$, this hull would meet $v=0$ only at $T_1$,
contradicting $T_2\in K$. Hence $\mu=0$.
The other width puts the $u$-projection $[0,1/2]$ of $T$ in
the interval $[\lambda-\cos\theta,\lambda]$ of $L$, giving
\begin{equation}\label{al-forced-distance-range}
 \frac12\le\lambda\le\cos\theta.
\end{equation}
These bounds and $0<\sin\theta<\sqrt3/4$ are precisely the
conditions used in Step~2 of Proposition~\ref{prop:rigidity}
to prove that $L_1,T_1,L_2,T_3$ form a strictly convex quadrilateral.
In particular, all four sides are supporting edges.

Write $R_1(a)=(\xi,\eta)$. The rectangle lies in $v\ge0$ and
meets $v=0$, so its lower side has height zero. Thus $\eta=0$ and
$R_1(a)\in\overline{T_1L_2}$, giving $\xi\ge0$. The adjacent
supporting line through $L_1,T_1$ is
\[
 \sin\theta\,u+(\cos\theta-\lambda)v=0,
\]
with $K$ on the nonnegative side. By \eqref{al-forced-distance-range},
both coefficients are nonnegative. The minimum on the rectangle is
$\xi\sin\theta$, attained at $R_1(a)$ and along its short side if
$\lambda=\cos\theta$. Contact forces $\xi=0$.
Consequently
\[
 R_1(a)=T_1,\quad R_2(a)=(a,0),\quad
 R_3(a)=(a,b),\quad R_4(a)=(0,b).
\]

The supporting line through $L_2,T_3$ has equation
\[
 \frac{\sqrt3}{4}u+(\lambda-\tfrac14)v
       =\frac{\sqrt3}{4}\lambda.
\]
The hull lies on the side containing $T_1$, where the left side
is at most $(\sqrt3/4)\lambda$. Since both coefficients are positive,
the maximum on $R(a)$ occurs at $R_3(a)$. Its contact gives
\begin{equation}\label{al-A9}
 \left(\frac{\sqrt3}{4}-b\right)\lambda
       =\frac{\sqrt3 a}{4}-\frac b4,\qquad
 \lambda=\lambda_*(a).
\end{equation}
All relative translations are now determined.

Conversely, we construct the placement in \eqref{al-placement}
and verify its contacts. We first establish the inequalities
needed for the construction.
\begin{equation}\label{al-contact-heights}
 0<\sin\theta_*(a)<b<\frac{\sqrt3}{4}.
\end{equation}
Substituting $a=1-2b$ into the balance \eqref{al-A1} gives
\[
 b(4\cos\theta-2\sqrt3)
 =\sin\theta-\sqrt3(1-\cos\theta).
\]
To compare $b$ with $\sin\theta$, subtract
$(4\cos\theta-2\sqrt3)\sin\theta$ from both sides and use
$(1-\cos\theta)/\sin\theta=\tan(\theta/2)$. This gives
\[
 (4\cos\theta-2\sqrt3)(b-\sin\theta)
 =\sin\theta\left(1+2\sqrt3-4\cos\theta
                         -\sqrt3\tan\frac{\theta}{2}\right).
\]
For $0<\theta<\pi/6$, the coefficient on the left is positive.
Moreover, $\cos\theta<1$ and $\tan(\theta/2)<2-\sqrt3$ give
\[
 1+2\sqrt3-4\cos\theta-\sqrt3\tan(\theta/2)
 >1+2\sqrt3-4-\sqrt3(2-\sqrt3)=0.
\]
Thus $\sin\theta<b$. Together with $b\le1/3<\sqrt3/4$,
this proves \eqref{al-contact-heights}.

Since $b\le1/3$, the denominator $\sqrt3-4b$ is positive.
Using \eqref{al-A1}, \eqref{al-lambda}, and $\sin\theta<b$, we obtain
\[
 \lambda_*(a)-\cos\theta
 =\frac{\sin\theta-b}{\sqrt3-4b}<0,\qquad
 \lambda_*(a)-a=\frac{b(4a-1)}{\sqrt3-4b}>0.
\]
Moreover,
\[
 2(\sqrt3-4b)\bigl(\lambda_*(a)-\tfrac12\bigr)
 =(2\sqrt3-1)a+1-\sqrt3\ge\frac{2-\sqrt3}{3}>0.
\]
Thus
\begin{equation}\label{al-ineq}
 \max\{a,\tfrac12\}<\lambda_*(a)<\cos\theta_*(a).
\end{equation}
Construct the placement in \eqref{al-placement} and set
$K_0=\conv\{L_1,T_1,L_2,T_3\}$. By \eqref{al-ineq} and
\eqref{al-contact-heights}, the hypotheses of the convexity
calculation in Step~2 of Proposition~\ref{prop:rigidity} hold,
so $L_1,T_1,L_2,T_3$ form a strictly convex quadrilateral in that
order. The bound $\lambda_*(a)>\max\{1/2,a\}$ puts $T_2,R_2(a)$
strictly between $T_1$ and $L_2$.
Equation \eqref{al-A9} places $R_3(a)$ on the line $L_2T_3$.
Its height $0<b<\sqrt3/4$ puts it strictly between the endpoints.

For the last contact, the line through $R_4(a)=(0,b)$ and
$T_3=(1/4,\sqrt3/4)$ is
\[
 v=(\sqrt3-4b)u+b.
\]
For $L_1=(\lambda_*(a)-\cos\theta,\sin\theta)$ to lie on this line, it suffices that
\begin{equation}\label{al-A10}
 \sin\theta+(\sqrt3-4b)\cos\theta
 =\sqrt3 a=(\sqrt3-4b)\lambda_*(a)+b.
\end{equation}
The first equality follows from \eqref{al-A1}, and the second
from \eqref{al-lambda}. Thus $L_1,R_4(a),T_3$ are collinear.
Since $\sin\theta<b<\sqrt3/4$, the point $R_4(a)$ lies in the
relative interior of $\overline{L_1T_3}$.

All triangle and rectangle vertices therefore belong to $K_0$,
and its four defining vertices belong to $L\cup T$. Hence
$K_0=\conv(L\cup T\cup R(a))$. The unit segment $L$ is a
diagonal of $K_0$, so the area is half the vertical separation
of $T_1$ and $T_3$ in the original frame. By \eqref{al-value},
\[
 \area(K_0)=\frac12\bigl(y(T_3)-y(T_1)\bigr)
 =\frac{\sin\theta+\sqrt3\cos\theta}{8}=A_*(a).
\]
\end{proof}

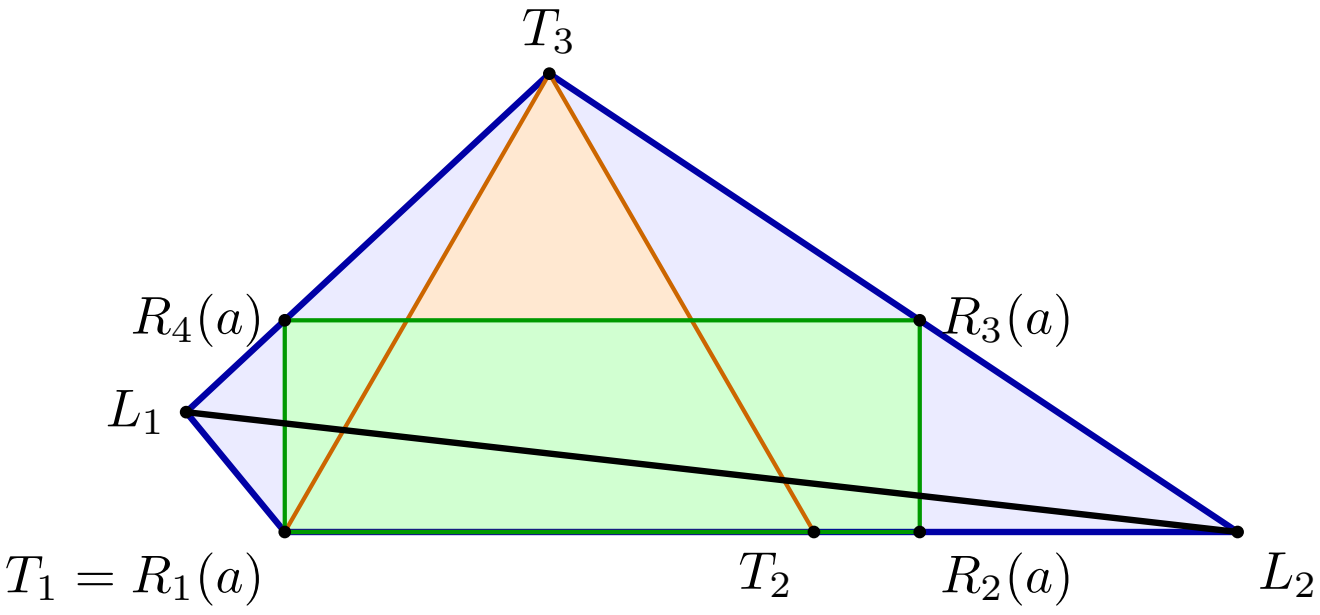
\begin{figure}[htbp]
\centering
\begin{tikzpicture}[scale=7.0,line join=round,line cap=round]
\pgfmathsetmacro{\ra}{0.60}
\pgfmathsetmacro{\rb}{(1-\ra)/2}
\pgfmathsetmacro{\rp}{sqrt(3)-4*\rb}
\pgfmathsetmacro{\rc}{(sqrt(3)*\ra*\rp+sqrt(1+\rp*\rp-3*\ra*\ra))/(1+\rp*\rp)}
\pgfmathsetmacro{\rs}{sqrt(3)*\ra-\rp*\rc}
\pgfmathsetmacro{\rlam}{(sqrt(3)*\ra-\rb)/\rp}
\coordinate (Al) at ({\rlam-\rc},\rs);
\coordinate (Ar) at (\rlam,0);
\coordinate (Ab) at (0,0);
\coordinate (At) at (.5,0);
\coordinate (Ap) at (.25,{sqrt(3)/4});
\coordinate (Aq) at (\ra,0);
\coordinate (Au) at (\ra,\rb);
\coordinate (Av) at (0,\rb);
\fill[blue!8] (Al)--(Ab)--(Ar)--(Ap)--cycle;
\fill[orange!18] (Ab)--(At)--(Ap)--cycle;
\fill[green!18] (Ab)--(Aq)--(Au)--(Av)--cycle;
\draw[very thick,blue!65!black] (Al)--(Ab)--(Ar)--(Ap)--cycle;
\draw[thick,orange!80!black] (Ab)--(At)--(Ap)--cycle;
\draw[thick,green!60!black] (Ab)--(Aq)--(Au)--(Av)--cycle;
\draw[very thick] (Al)--(Ar);
\foreach \t in {Al,Ar,Ab,At,Ap,Aq,Au,Av} \fill (\t) circle (.006);
\node[left,font=\small] at (Al) {$L_1$};
\node[below right,font=\small] at (Ar) {$L_2$};
\node[below left,font=\small] at (Ab) {$T_1=R_1(a)$};
\node[below left,font=\small] at (At) {$T_2$};
\node[above,font=\small] at (Ap) {$T_3$};
\node[below right,font=\small] at (Aq) {$R_2(a)$};
\node[right,font=\small] at (Au) {$R_3(a)$};
\node[left,font=\small] at (Av) {$R_4(a)$};
\end{tikzpicture}
\caption{The placement $\widehat X(a)$ at $a=3/5$, in the triangle
frame. The base of $R(a)$ lies on the triangle's base line and shares
the corner $T_1$. Its two upper corners lie on the upper hull edges.
At $a=1/2$, the additional coincidence $R_2(a)=T_2$ recovers
Figure~\ref{fig:final}.}
\label{fig:alpha-phase}
\end{figure}

Figure~\ref{fig:alpha-phase} shows the placement $\widehat X(a)$ at $a=3/5$.

\Needspace{14\baselineskip}
\subsection{The sharp value and equality configurations}

Combining the angular minimum with attainment at the diagonal pair
gives the sharp value and the minimizing placements above the threshold.

\begin{theorem}\label{thm:alpha}
Let $a_c$ be given by Proposition~\ref{prop:al-threshold}.
For every $a\in[a_c,1)$,
\[
 m(a)=A_*(a)
 =\frac14\cos\left(\frac\pi6-\theta_*(a)\right)
 =\frac{\sqrt3 a+2(1-a)\cos\theta_*(a)}8,
\]
and $\widehat X(a)$ attains this value. For $a\in(a_c,1)$, the
minimizing configurations form a single orbit under Euclidean
isometries. With $L$ fixed, the orbit consists of four placements
\[
 \widehat X(a),\quad \rho_\pi\widehat X(a),\quad
 \sigma_\parallel\widehat X(a),\quad
 \sigma_\perp\widehat X(a),
\]
under the isometries preserving $L$ from Theorem~\ref{thm:A}.
At $a=a_c$, it remains open whether the second pair
$(\phi_\times(a_c),\theta_*(a_c))$ minimizing the angular bound
also admits a placement of hull area $A_*(a_c)$.
\end{theorem}
\begin{proof}
Propositions~\ref{prop:al-twoangle} and~\ref{cor:al-angular} give
$m(a)\ge A_*(a)$ on $[a_c,1)$. Proposition~\ref{prop:al-equality}
gives equality by the placement $\widehat X(a)$. At $a=a_c$,
the two reduced angular equality pairs are those of
Proposition~\ref{cor:al-angular}.

For $a>a_c$, write $\theta=\theta_*(a)$. By
Proposition~\ref{cor:al-angular}, every minimizing placement has angles in the classes
 $\pm(\theta,\theta)$ modulo $(\pi,\pi/3)$. Since
$a>a_c>1/3$, the placement directions are taken modulo
$(\pi,2\pi/3)$. The possible placement angles are
\[
\begin{gathered}
 (\theta,\theta),\qquad(\theta,\theta+\pi/3),\\
 (\pi-\theta,\pi/3-\theta),\qquad
 (\pi-\theta,2\pi/3-\theta).
\end{gathered}
\]
These pairs are distinct since $0<\theta<\pi/6$. As in the proof of
Theorem~\ref{thm:A}, the isometries preserving $L$ carry the first
pair to all four. Proposition~\ref{prop:al-equality} gives exactly
one placement at the first pair, hence one at each of the others.
\end{proof}

For $a\in(a_c,1)$, the representative $\widehat X(a)$ has the
translations and supporting-line contacts of Proposition~\ref{prop:al-equality}.
Its distinct base coordinates are drawn from $0,1/2,a,\lambda_*(a)$,
with $T_1=R_1(a)$ at zero and $\lambda_*(a)>\max\{a,1/2\}$.
The only further coincidence on the base is $T_2=R_2(a)$ at $a=1/2$.
Off the base, $L_1$, the two distinct upper rectangle corners,
and $T_3$ have heights $\sin\theta_*(a)$, $b$, and $\sqrt3/4$,
respectively. These heights are strictly ordered by
\eqref{al-contact-heights}. Thus each minimizer has eight distinct
body-vertex points for $a\ne1/2$ and seven for $a=1/2$.

\subsection{Behavior below the threshold}
\label{subsec:numerical-transition}

\begin{proposition}\label{prop:al-screen-below}
For every $1/3\le a<a_c$, there are directions with
$M_a(\phi,\psi)<A_*(a)$.
\end{proposition}
\begin{proof}
At $(\phi_\times(a),\theta_*(a))$, identity \eqref{al-A6}
applies because $\theta_*(a)<\phi_\times(a)<\pi/6$.
The two width contributions coincide there, giving
$f_a=B_a(\phi_\times(a))<A_*(a)$ by
Proposition~\ref{prop:al-threshold}. The height term equals $A_*(a)$.
Keep $\phi=\phi_\times(a)$ fixed and decrease $\psi$ slightly from
$\theta_*(a)>0$. Then $g(\psi)<A_*(a)$, and continuity preserves
the strict inequality for $f_a$.
\end{proof}

\begin{remark}\label{rem:al-self}
Adding the rectangle's widths to the maxima in \eqref{al-fa}
gives the same angular minimum $A_*(a)$ and the same angular
equality pairs on $[a_c,1)$. Below $a_c$, the strengthened
angular bound still takes values strictly below $A_*(a)$.

Indeed, $b\le1/3<\sqrt3/4$, so the short-side width is always
smaller than the first triangle entry. At the diagonal pair,
$a<\lambda_*(a)<\cos\theta_*(a)$ by \eqref{al-ineq}. At
$\phi=\phi_\times(a)$ for $a\le a_c$, we have
$a\le a_c<1/2<\cos\phi_\times(a)$, independently of $\psi$.
Thus the perturbation in Proposition~\ref{prop:al-screen-below}
also works for the strengthened bound. These conclusions persist if
we include $V(L,R(a))$ and $V(T,R(a))$, which are bounded by $f_a$,
and $\area(T)$, which is smaller than $g(\psi)$.
\end{remark}

Proposition~\ref{prop:al-existence} gives $m(a)\le A_*(a)$ throughout
$[1/3,1)$. For $a<a_c$, Proposition~\ref{prop:al-screen-below} shows
that the angular bound no longer establishes equality. It remains to
determine for which of these values the placement $\widehat X(a)$
is minimizing.

\paragraph{Corner placements.}
Two candidate contact patterns account for the change in geometry
near $a=2/5$. In both, a triangle vertex $P$ is also a rectangle
corner, a long side of $R(a)$ lies on $L_1P$, and the second triangle
vertex is $L_2$. Let $W$ be the third vertex of $T$ and $Y$ the
rectangle corner opposite $P$. The proposed hull, in cyclic order,
is $L_1PL_2Y$. In the pattern denoted by $\Gamma$, $W$ lies on
$\overline{L_2Y}$, giving a $60^\circ$ hull angle at $L_2$. In
the pattern denoted by $\Gamma'$, $W$ lies on $\overline{L_1Y}$.
The latter pattern is observed below $2/5$, where the angle at
$L_2$ in the sampled hulls exceeds $60^\circ$.

For the contact equations, write $\beta=\angle L_1L_2P$ and
place $P$ below the line of $L$. In the normalization $L_1=(0,0)$,
$L_2=(1,0)$, the candidates are given by
\[
 \begin{aligned}
 P&=(1-\tfrac12\cos\beta,-\tfrac12\sin\beta),&
 r&=|P|=\tfrac12\sqrt{5-4\cos\beta},\\
 Y&=P-aP/r+bP^\perp/r,&
 W&=L_2+\tfrac12(-\cos(\pi/3-\beta),\sin(\pi/3-\beta)).
 \end{aligned}
\]
The required collinearity is $\det(Y-L_2,W-L_2)=0$ for $\Gamma$
and $\det(Y,W)=0$ for $\Gamma'$. These equations describe the
contacts on the lines. Feasibility also requires that the points
lie on the indicated segments and that the proposed quadrilateral
contain all the vertices. When this is the hull with diagonal $L$,
its area is half the vertical separation of $P$ and $Y$. Substituting
their coordinates gives
\begin{equation}\label{al-corner-area}
 \frac{a\sin\beta+b(2-\cos\beta)}
 {2\sqrt{5-4\cos\beta}}.
\end{equation}

At a junction with $W=Y$, the rectangle diagonal $PY$ is a side
of the triangle. The equation $a^2+(1-a)^2/4=1/4$ then gives
$a=2/5$ in the allowed range. The exact placement below realizes
this junction.

\begin{figure}[htbp]
\centering
\includegraphics[width=0.82\linewidth]{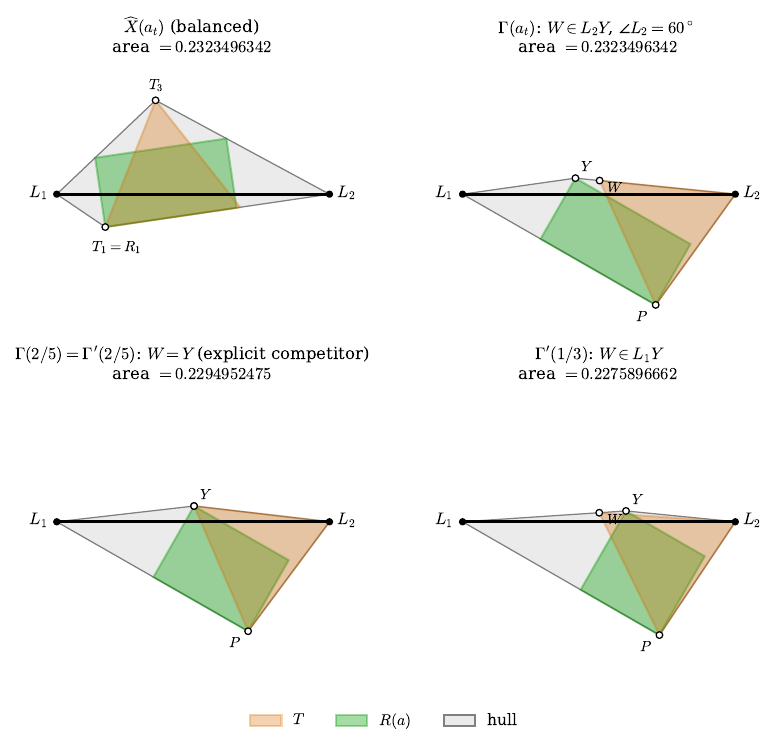}
\caption{The top panels show the balanced placement and the
$\Gamma$ candidate at the estimated crossing $a_t$, with areas
agreeing to the displayed precision. The lower panels show the
junction at $a=2/5$ and a numerical $\Gamma'$ candidate at $a=1/3$.
The point $P$ is a common
vertex of $T$ and $R(a)$, $Y$ is the opposite rectangle corner,
and $W$ is the third vertex of $T$. Here $\angle L_2$ in the
upper-right panel refers to the hull angle.}
\label{fig:corner-candidates}
\end{figure}

\paragraph{Numerical evidence.}
Solutions of the contact equations and sampled placement searches
suggest that $\Gamma'$ gives the least area for $1/3\le a<2/5$,
that $\Gamma$ gives it for $2/5<a<a_t$, and that $\widehat X(a)$
gives it for $a_t<a<a_c$. The candidate area for $\Gamma$ crosses
$A_*(a)$ numerically at
\[
 a_t\approx0.48642556,\qquad A_*(a_t)\approx0.23234963 .
\]
Figure~\ref{fig:corner-candidates} shows the two candidates near
the crossing and the corner contacts at two smaller parameters.
Here $a_c$ is the proved threshold for the angular bound, whereas
$a_t$ estimates a change in the minimizing geometry. Global
minimality of these candidates below $a_c$ remains conjectural.

\paragraph{An exact competitor.}
At $a=2/5$, we construct a placement with hull area strictly below
$A_*(2/5)$.
Put $b=3/10$ and choose $e=e_\phi$, $f=e_\phi^\perp$ with
$\sin\phi=(3+4\sqrt3)/20$ and $0<\phi<\pi/2$.
Let $d=ae+bf$ and
$z=L_2-d/2+(\sqrt3/2)d^\perp$.
Take the rectangle $z+[0,a]e+[0,b]f$ and the triangle with vertices
$L_2,z+d,z$. Since $|d|=1/2$, this triangle is equilateral of
side $1/2$.

Use coordinates in the orthonormal basis $(e,f)$ with origin $L_1$.
Write $s=\sin\phi$ and $c=\cos\phi$. Then
\[
 s=\frac{3+4\sqrt3}{20},\qquad
 c=\sqrt{1-s^2}=\frac{\sqrt{343-24\sqrt3}}{20},\qquad
 t=c-\frac{a+\sqrt3b}{2},
 \quad a=\frac25,\quad b=\frac3{10}.
\]
The construction gives
\[
 L_1=(0,0),\quad z=(t,-b),\quad L_2=(c,-s),\quad
 z+d=(t+a,0).
\]
The remaining rectangle corners are $(t+a,-b)$ and $(t,0)$.
The bounds $1.732<\sqrt3<1.733$ and $0.867<c<0.869$ give
$0.407<t<0.410$ and $b<s<0.497$. In particular,
$bc-ts>0.3(0.867)-0.410(0.497)>0$, and
$c-t-a=(\sqrt3 b-a)/2>0$.
The four successive turns of $(L_1,z,L_2,z+d)$ are
\[
 bc-ts,\quad \sqrt3/8,\quad s(t+a),\quad b(t+a),
\]
so this is a strictly convex quadrilateral. The corner $(t,0)$
lies on its edge from $z+d$ to $L_1$. For the other corner
$(t+a,-b)$, the four oriented edge determinants are
\[
 ab,\quad a(s-b),\quad b(c-t-a),\quad b(t+a),
\]
all positive. Thus all body vertices lie in this quadrilateral,
and its defining vertices belong to the bodies. The hull area is
\[
 \frac{as+bc}{2}
 =\frac{3+4\sqrt3}{100}
   +\frac3{400}\sqrt{343-24\sqrt3}\approx0.2294952475.
\]
For the strict upper bound $0.23$, use $\sqrt3<1.733$ and
$\sqrt{343-24\sqrt3}<17.4$.

For comparison, \eqref{al-angle-range} and \eqref{al-value} give
\[
 A_*(2/5)>
 \frac{\sqrt3}{20}+\frac3{20}\cos(\pi/12)>0.2305,
\]
using $\sqrt3>1.73$ and $\cos(\pi/12)>0.96$.
The terminating decimals in these inequalities are exact rationals.
Thus $m(2/5)<A_*(2/5)$.

In this placement the opposite rectangle corners $z,z+d$ are
also triangle vertices. Reflection in the line of $L$ puts
$z+d$ at $P$ and $z$ at $Y=W$ in the notation above.
Numerical minimization of $M_{2/5}$ suggests that its minimum
coincides with this competitor area. A global lower bound matching
the exact area is still needed to establish $m(2/5)$.

The sampled candidate areas suggest a local maximum near $a_t$,
where the sampled $\Gamma$ curve rises to meet the decreasing $A_*(a)$.
If the predicted minimum at that parameter is established, the three
witnesses $L,T,R(a_t)$ would give a convex universal-cover lower bound
above the earlier bound $0.232239$ of Khandhawit, Pagonakis, and
Sriswasdi~\cite{KPS13}. The numerical candidate areas alone give
upper estimates for the three-object minimum at sampled feasible
placements.

\section{Keller's crinkled-worm parallelogram}\label{sec:C}

We next replace the rectangle by Keller's crinkled-worm
parallelogram $C$ \cite{Keller26}. We retain $L=\overline{L_1L_2}$, the triangle
vertices $T_1,T_2,T_3$, and the directions $(\phi,\psi)$ of
Sections~\ref{sec:A} and~\ref{sec:alpha}. Here $\phi$ is the direction
of a long side of $C$. As before, put
\[
 A_L(T,C)=\area\bigl(\conv(L\cup T\cup C)\bigr).
\]
We allow independent reflections, so both chiralities of $C$
occur. Since reflection of the entire configuration preserves
the hull area, we first consider one chirality and recover the
other by reflection.

\subsection{The parallelogram and the angular bound}

Keller's crinkled worm has successive vertices
\[
 (0,0),\qquad
 \left(\frac7{128},\zeta\right),\qquad
 \left(\frac{105}{128},-\zeta\right),\qquad
 \left(\frac78,0\right),
 \qquad \zeta=\frac{\sqrt{8745}}{1024}.
\]
Its two outer edges have length $109/1024$, and the middle edge has
length $403/512$, so its total length is one. Its convex hull is the
parallelogram generated by
\[
 \left(\frac{105}{128},-\zeta\right)
 \quad\hbox{and}\quad
 \left(\frac7{128},\zeta\right).
\]
Write $p,q$ for their lengths and $\gamma$ for the counterclockwise
angle from the first vector to the second. Thus
\begin{equation}\label{C-data}
 p=\frac{\sqrt{714345}}{1024},\qquad q=\frac{109}{1024},\qquad
 \cos\gamma=\frac{38295}{109\sqrt{714345}},\qquad
 \sin\gamma=\frac{896\sqrt{8745}}{109\sqrt{714345}}.
\end{equation}
The last two expressions come from the dot product and determinant
of the generators. In the frame of the long side, the short
generator has components
\begin{equation}\label{C-components}
 \rho=q\cos\gamma=\frac{38295}{1024\sqrt{714345}},\qquad
 \eta=q\sin\gamma=\frac{7\sqrt{8745}}{8\sqrt{714345}}.
\end{equation}
In particular, $\area(C)=p\eta$.
The dot product and determinant in \eqref{C-data} satisfy
\[
 38295^2+896^2\cdot8745=714345\cdot109^2.
\]

We write $h=\sqrt3/4$ for the
height of $T$.
The exact expressions above give the convenient rational bounds
\begin{equation}\label{C-coarse}
 0.825<p<0.826,\qquad 0.044<\rho<0.045,\qquad
 0.096<\eta<0.097.
\end{equation}
They follow by squaring the positive quantities, as do
$1.732<\sqrt3<1.733$. All terminating decimals used as bounds
in this section denote exact rationals.
Since $\tan\gamma=\eta/\rho$, these bounds also give
$2<\tan\gamma<3<2+\sqrt3$, and hence
\begin{equation}\label{C-gamma-range}
 \frac\pi3<\gamma<\frac{5\pi}{12}<\frac\pi2.
\end{equation}

Up to translation, a \emph{direct} placement of $C$ is the Minkowski
sum of the segments $[0,p]e_\phi$ and $[0,q]e_{\phi+\gamma}$.
A \emph{mirror} placement uses $[0,q]e_{\phi-\gamma}$ as the
second segment.
The long-side direction has period $\pi$ in either chirality,
whereas the triangle direction $\psi$ has period $2\pi/3$.
The parallelogram has no reflection symmetry, since its adjacent
sides are unequal and its angles are not right angles.
Reflecting the entire configuration in the line of $L$ interchanges
the two chiralities and preserves area. Thus it suffices to prove
the angular lower bound for direct placements.

\begin{lemma}[Parallelogram mixed area]\label{lem:C-par}
Let $K$ be a convex polygon containing a parallelogram $C$ with side
lengths $p,q$. Let $n_1,n_2$ be unit normals to sides of lengths
$p,q$, respectively. Then
\[
 \area(K)\ge V(K,C)
 =\frac p2w_K(n_1)+\frac q2w_K(n_2).
\]
Equality in the first inequality holds if and only if $C$ meets
the supporting line of every edge of $K$.
\end{lemma}
\begin{proof}
Pairing opposite edges of $C$ in \eqref{eq:mixeddef} gives the
formula for $V(K,C)$. By symmetry of mixed area, the inequality
and its equality condition follow from Lemma~\ref{lem:contacts}.
\end{proof}

For a direct placement, the long and short sides have normals
$e_\phi^\perp$ and $e_{\phi+\gamma}^\perp$, respectively.
Using the widths of $L,T,C$ in these directions, define
\begin{align}
 f_C(\phi,\psi)
 &=\frac p2\max\left\{|\sin\phi|,
       \frac12\cos\left(\frac\pi6-\delta(\psi-\phi)\right),\eta\right\}
       \notag\\
 &\quad+\frac q2\max\left\{|\sin(\phi+\gamma)|,
       \frac12\cos\left(\frac\pi6-\delta(\psi-\phi-\gamma)\right),
       p\sin\gamma\right\},\label{C-f}\\
 M_C(\phi,\psi)&=\max\{f_C(\phi,\psi),g(\psi)\}.\label{C-M}
\end{align}
Here $\delta$ is the folded angle from Section~\ref{subsec:angularbound}
and $g$ is the height bound in \eqref{eq:g}. The entry
$p\sin\gamma$ is the width of $C$ perpendicular to its short side.
It will supply a second restriction on $\phi$ in Section~\ref{subsec:C-angular}.

\begin{proposition}\label{prop:C-twoangle}
Every direct placement with directions $(\phi,\psi)$ satisfies
$A_L(T,C)\ge M_C(\phi,\psi)$.
\end{proposition}
\begin{proof}
For $K=\conv(L\cup T\cup C)$, apply Lemma~\ref{lem:C-par} with
$n_1=e_\phi^\perp$ and $n_2=e_{\phi+\gamma}^\perp$.
Each width of $K$ is at least the corresponding maximum of the
widths of $L,T,C$. Using \eqref{eq:lwalpha}, \eqref{eq:tw}, and
\eqref{eq:fold}, we obtain $\area(K)\ge V(K,C)\ge f_C(\phi,\psi)$
with $f_C$ as in \eqref{C-f}.
The height bound in Lemma~\ref{lem:bounds}(b), applied to the
segment joining the lowest and highest vertices of $T$, gives
$\area(K)\ge g(\psi)$ by \eqref{eq:g}. Taking the maximum in
\eqref{C-M} gives the claim.
\end{proof}

\subsection{The balancing angle}

Consider $\phi=\psi=-x$ with $0\le x\le\pi/6$. The width of $T$
perpendicular to the long side of $C$ is $h$. If the maxima
in \eqref{C-f} equal $h$ and $\sin(\gamma-x)$, respectively,
equating $f_C(-x,-x)$ and $g(-x)$ gives
\[
 \frac14\cos\left(\frac\pi6-x\right)
 =\frac{hp}{2}+\frac q2\sin(\gamma-x).
\]
We solve the balance on $[0,\pi/6]$ and check the two maxima at its root.

\begin{lemma}\label{lem:C-root}
There is a unique $\theta_C\in(0,\pi/6)$ satisfying
\begin{equation}\label{C-tie}
 (\sqrt3-4\eta)\cos\theta_C+(1+4\rho)\sin\theta_C=\sqrt3p.
\end{equation}
Moreover, $\theta_C<0.08$. Set
\begin{equation}\label{C-value}
 A_C=\frac14\cos\left(\frac\pi6-\theta_C\right)
     =\frac{hp}{2}+\frac q2\sin(\gamma-\theta_C).
\end{equation}
Then
\[
 \theta_C\approx0.075364388405676695,\qquad
 A_C\approx0.225303419787515300.
\]
At $(\phi,\psi)=(-\theta_C,-\theta_C)$, the first maximum in
\eqref{C-f} is attained uniquely by the width of $T$, and the
second by the width of $L$. Consequently,
$f_C(-\theta_C,-\theta_C)=g(-\theta_C)=M_C(-\theta_C,-\theta_C)=A_C$.
\end{lemma}
\begin{proof}
The difference between the two sides of the proposed balance is
\begin{equation}\label{C-residual}
 f_0(x)=\frac14\cos\left(\frac\pi6-x\right)
       -\frac{hp}{2}-\frac{\eta\cos x-\rho\sin x}{2}.
\end{equation}
It has derivative
\[
 f_0'(x)=\frac14\sin\left(\frac\pi6-x\right)
             +\frac{\eta\sin x+\rho\cos x}{2}>0
 \qquad(0\le x\le\pi/6).
\]
The bound \eqref{C-coarse} gives
$8f_0(0)=\sqrt3(1-p)-4\eta<0$.
To bound $\theta_C$ from above, take $x_0=2\arctan(1/25)<0.08$.
The half-angle formulas give $\cos x_0=312/313$ and $\sin x_0=25/313$.
Expanding the cosine in \eqref{C-residual} gives
\[
 8f_0(x)=(\sqrt3-4\eta)\cos x+(1+4\rho)\sin x-\sqrt3p.
\]
The rational estimates in \eqref{C-coarse} and the bounds for
$\sqrt3$ yield
\[
 8f_0(x_0)>
 \frac{1.344\cdot312+1.176\cdot25}{313}-1.733(0.826)>0.
\]
By strict monotonicity and the signs at $0$ and $x_0$,
the unique root in $(0,\pi/6)$ satisfies $0<\theta_C<x_0<0.08$.
The expanded balance is \eqref{C-tie}, and its common value
is \eqref{C-value}.

At $\phi=\psi=-\theta_C$, the first maximum equals $h$ because
$\sin\theta_C<0.08<\eta<h$. For the second maximum, multiply
the entries by $q$. Since $\theta_C<x_0$, we have
$\cos\theta_C>312/313$ and $\sin\theta_C<25/313$. The segment
therefore contributes
\[
 q\sin(\gamma-\theta_C)=\eta\cos\theta_C-\rho\sin\theta_C
 >\frac{0.096\cdot312-0.045\cdot25}{313}>0.092.
\]
The parallelogram contributes $p\eta<0.081$, and the triangle
contributes at most $q/2<0.054$ because its diameter is $1/2$.

Thus the two maxima satisfy the strict comparisons
\begin{equation}\label{C-branches}
 \sin\theta_C<h,\qquad \eta<h,\qquad
 \sin(\gamma-\theta_C)>\max\{p\sin\gamma,\tfrac12\}.
\end{equation}
With these maxima, \eqref{C-value} gives
$f_C(-\theta_C,-\theta_C)=g(-\theta_C)=A_C$.
\end{proof}

For an exact radical expression for the balancing angle, put
\[
 P=\sqrt3-4\eta,\qquad Q=1+4\rho,\qquad R=\sqrt3p,
 \qquad N=P^2+Q^2.
\]
With $c=\cos\theta_C$ and $s=\sin\theta_C$, the balance gives
$Pc+Qs=R$. Moreover,
\[
 Qc-Ps=8f_0'(\theta_C)>0,
 \qquad (Pc+Qs)^2+(Qc-Ps)^2=N.
\]
Thus $N-R^2>0$ and the positive square-root branch gives
\begin{equation}\label{C-radicals}
 \cos\theta_C=\frac{PR+Q\sqrt{N-R^2}}{N},\qquad
 \sin\theta_C=\frac{QR-P\sqrt{N-R^2}}{N}.
\end{equation}

\subsection{The angular minimum}\label{subsec:C-angular}

\begin{proposition}\label{prop:C-angular}
For the direct chirality,
\[
 M_C(\phi,\psi)\ge A_C
\]
for all angles, with equality if and only if
\[
 (\phi,\psi)\equiv(-\theta_C,-\theta_C)
 \pmod{(\pi,\pi/3)}.
\]
The period $\pi/3$ here is the width period of the triangle.
\end{proposition}
\begin{proof}
\emph{Step 1. Restrict the directions.}
Write $\theta=\theta_C$ and suppose that
$M_C(\phi,\psi)\le A_C$. Since $g(\psi)\le A_C=g(-\theta)$
and $d\mapsto\cos(\pi/6-d)$ is strictly increasing on $[0,\pi/6]$,
we have $\delta(\psi)\le\theta$. By the period $\pi/3$ of $M_C$
in $\psi$, we may take $-\theta\le\psi\le\theta$.

The first maximum in \eqref{C-f} is at least $h$. Taking the
segment width in the second maximum and using \eqref{C-value} gives
\[
 \frac{hp}{2}+\frac q2|\sin(\phi+\gamma)|
 \le f_C(\phi,\psi)\le A_C
 =\frac{hp}{2}+\frac q2\sin(\gamma-\theta).
\]
Hence $|\sin(\phi+\gamma)|\le\sin(\gamma-\theta)$.
Choose $\phi$ modulo $\pi$ so that $\phi+\gamma\in[-\pi/2,\pi/2]$.
On this interval $|\sin(\phi+\gamma)|=\sin|\phi+\gamma|$.
Since $0<\gamma-\theta<\pi/2$, strict increase of sine gives
$|\phi+\gamma|\le\gamma-\theta$. Subtracting $\gamma$ yields
\begin{equation}\label{C-first-window}
 \theta-2\gamma\le\phi\le-\theta.
\end{equation}

\smallskip\noindent
\emph{Step 2. Further restrict the parallelogram direction.}
To obtain an interval with $|\phi|<\pi/6$, we use the segment width
in the first maximum of \eqref{C-f} and the width $p\sin\gamma$
of $C$ in the second. This gives
\[
 \frac p2|\sin\phi|+\frac{p\eta}{2}\le f_C(\phi,\psi)\le A_C.
\]
At $(-\theta,-\theta)$, the first maximum is strictly larger than
$\sin\theta$ by \eqref{C-branches}, and $f_C=A_C$. Hence
$\sin\theta<(2A_C-p\eta)/p$. For the upper bound,
\eqref{C-value} gives $2A_C<hp+\eta$, since
$\sin(\gamma-\theta)<\sin\gamma$. Therefore
\[
 \frac{2A_C-p\eta}{p}<h+\frac{1-p}{p}\eta
 <\frac7{16}+\frac1{40}<\frac12,
\]
using $h<7/16$, $p>4/5$, and $\eta<1/10$.
We may thus set
\begin{equation}\label{C-cutoff}
 \phi_{\max}=\arcsin\left(\frac{2A_C-p\eta}{p}\right),
 \qquad \theta<\phi_{\max}<\frac\pi6.
\end{equation}
Since $\gamma<\pi/2$, the interval in \eqref{C-first-window}
is contained in $[-\pi,0]$. On $[-\pi,0]$ the inequality
$|\sin\phi|\le\sin\phi_{\max}$ leaves the intervals
$[-\pi,-\pi+\phi_{\max}]$ and $[-\phi_{\max},0]$. We have
\[
 \theta-2\gamma>-5\pi/6>-\pi+\phi_{\max},\qquad
 \theta-2\gamma<-\pi/2<-\phi_{\max},
\]
by \eqref{C-gamma-range}, $\theta<\pi/6$, and \eqref{C-cutoff}.
The first comparison excludes the interval adjacent to $-\pi$.
The second, together with $\theta<\phi_{\max}$, gives the
intersection $[-\phi_{\max},-\theta]$.

\smallskip\noindent
\emph{Step 3. Reduce to one angle.}
Put $x=-\phi\in[\theta,\phi_{\max}]$.
Then $\psi+x\in[x-\theta,x+\theta]\subset[0,\pi/3]$.
The two distances defining $\delta(\psi+x)$ are $\psi+x$
and $\pi/3-(\psi+x)$. The first is at least $x-\theta$,
with equality only at $\psi=-\theta$. The second satisfies
$\pi/3-(\psi+x)\ge\pi/3-x-\theta>x-\theta$ because $x<\pi/6$.
Thus $\delta(\psi-\phi)\ge x-\theta$. Since
$d\mapsto\cos(\pi/6-d)$ increases on $[0,\pi/6]$, this bounds
the triangle entry in the first maximum from below. The segment
entry in the second maximum is $\sin(\gamma-x)$ because
$0<\gamma-x<\pi/2$. Hence
\begin{equation}\label{C-G}
 f_C(\phi,\psi)\ge
 G_C(x):=\frac p4\cos\left(\frac\pi6+\theta-x\right)
                    +\frac q2\sin(\gamma-x).
\end{equation}
Both terms of $G_C$ are positive on $[\theta,\phi_{\max}]$,
since also $0<\pi/6+\theta-x\le\pi/6$. Hence $G_C''=-G_C<0$.

\smallskip\noindent
\emph{Step 4. Compare the endpoints and determine equality.}
We have $G_C(\theta)=A_C$ by \eqref{C-value}. To compare
$G_C(\phi_{\max})$ with this value, put $t=(\phi_{\max}-\theta)/2$.
The sum-to-product identities give
\[
 G_C(\phi_{\max})-G_C(\theta)
 =\frac{\sin t}{2}\left[p\sin(\pi/6-t)
                     -2q\cos(\gamma-\theta-t)\right].
\]
Here $0<t<\pi/12$, so $\sin(\pi/6-t)>\sin(\pi/12)>1/4$,
using $\sin^2(\pi/12)=(2-\sqrt3)/4>1/16$. Also
$\theta+t<\pi/6$ and $\gamma>\pi/3$, so
$\cos(\gamma-\theta-t)<\sqrt3/2$. The bracket is therefore
greater than $p/4-\sqrt3 q$, which is positive since $p^2>48q^2$.
Indeed, $714345>48\cdot109^2$ in \eqref{C-data}.
Strict concavity and the strict endpoint comparison give
$G_C(x)>A_C$ for $\theta<x\le\phi_{\max}$. Thus
$f_C(\phi,\psi)\le A_C$ forces $x=\theta$.

At $x=\theta$, we have $G_C(x)=A_C$, so equality holds in
\eqref{C-G}. The triangle entry is strictly increasing with the
folded angle, so the distance estimate of Step~3 is an equality.
It follows that $\psi=-\theta$.
The converse is Lemma~\ref{lem:C-root}.
\end{proof}

\subsection{Supporting-line contacts and the minimizing configuration}

We now determine the relative positions of the bodies at equality.
Reflection in the perpendicular bisector of $L$ sends the direct
pair $(-\theta_C,-\theta_C)$ to the mirror pair $(\theta_C,\theta_C)$
modulo the placement periods. We use this mirror pair so that $T$
has the same orientation as in the rectangle argument. The remaining
pairs are considered in Section~\ref{subsec:C-symmetry}.

Write $\theta=\theta_C$, $c=\cos\theta$, and $s=\sin\theta$.
Use coordinates $(u,v)$ with origin $T_1$ and orthonormal basis
$(e_\theta,e_\theta^\perp)$. Then
\[
 T_1=(0,0),\qquad T_2=(\tfrac12,0),\qquad T_3=(\tfrac14,h).
\]
In this frame a mirror placement of $C$ is a translate of
$[0,p](1,0)+[0,1](-\rho,\eta)$.
Let $C_1$ be the obtuse corner from which the long side points
to the right, and label the remaining vertices counterclockwise,
so $C_2-C_1=(p,0)$.

\begin{proposition}\label{prop:C-equality}
Suppose a mirror placement has $\phi=\psi=\theta_C$ and
$A_L(T,C)=A_C$. Then, in the frame above,
\begin{equation}\label{C-placement}
 \begin{gathered}
 L_2=(\lambda_C,0),\qquad L_1=(\lambda_C-c,s),\\
 C_1=T_1=(0,0),\quad C_2=(p,0),\quad
 C_3=(p-\rho,\eta),\quad C_4=(-\rho,\eta),
 \end{gathered}
\end{equation}
where
\begin{equation}\label{C-lambda}
 \lambda_C=\frac{h(p-\rho)-\eta/4}{h-\eta}
           \approx0.934079359298496002.
\end{equation}
Thus all relative translations are determined.
\end{proposition}
\begin{proof}
Let $K=\conv(L\cup T\cup C)$.
In the original coordinates, $T_1$ and $T_3$ are the unique
lowest and highest vertices of $T$: $s>0$ and
$hc-s/4>0$ because $\theta<\pi/6$.
Their vertical separation is $s/4+hc=2A_C$.
Equality in the height bound of Lemma~\ref{lem:bounds}(b)
therefore gives
\begin{equation}\label{C-hull}
 K=\conv\{L_1,T_1,L_2,T_3\}.
\end{equation}

In the $(u,v)$ frame, the unit normals to the long and short sides
of the mirror parallelogram can be taken as $n_1=(0,1)$ and
$n_2=(\sin\gamma,\cos\gamma)$. The width of $T$ along $n_1$ is $h$,
and that of $L$ along $n_2$ is $\sin(\gamma-\theta)$, since
$L_2-L_1=(c,-s)$. By Lemma~\ref{lem:C-par} and \eqref{C-value},
\[
 \begin{aligned}
 A_C=\area(K)&\ge V(K,C)=\frac p2 w_K(n_1)+\frac q2 w_K(n_2)\\
 &\ge \frac{hp}{2}+\frac q2\sin(\gamma-\theta)=A_C .
 \end{aligned}
\]
Thus $C$ meets the supporting line of every edge of $K$. Since
$p,q>0$, equality holds in each width estimate, giving
\begin{equation}\label{C-widths}
 w_K(n_1)=h,\qquad w_K(n_2)=\sin(\gamma-\theta).
\end{equation}

Write $L_2=(\lambda,\nu)$, so $L_1=(\lambda-c,\nu+s)$.
Since $T_1$ and $T_3$ realize the first width in \eqref{C-widths},
$K$ lies in $0\le v\le h$, so $\nu\ge0$. If $\nu>0$, the hull in
\eqref{C-hull}
meets $v=0$ only at $T_1$, contradicting $T_2\in K$.
Thus $\nu=0$. Now $T_2$ belongs to the base $\overline{T_1L_2}$,
so $\lambda\ge1/2$.
The second equality in \eqref{C-widths} implies that the projection
interval of $K$ along $n_2$ equals that of $L$. Since
$\ip{L_2-L_1}{n_2}=\sin(\gamma-\theta)>0$, the endpoints come from
$L_1$ and $L_2$ in that order. The projections of $T_1$ and $T_3$
then give, respectively,
\[
 (\lambda-c)\sin\gamma+s\cos\gamma\le 0,\qquad
 \tfrac14\sin\gamma+h\cos\gamma\le\lambda\sin\gamma.
\]
Dividing by $\sin\gamma>0$ gives
\begin{equation}\label{C-lambda-range}
 \frac14+h\cot\gamma\le\lambda
 \le c-s\cot\gamma<c.
\end{equation}

We now have $L_1=(\lambda-c,s)$ and $L_2=(\lambda,0)$ with
$1/2\le\lambda<c$ and $0<s<h$. These are the hypotheses of the
strict-convexity calculation in Step~2 of
Proposition~\ref{prop:rigidity}. Thus $L_1,T_1,L_2,T_3$ form a
strictly convex quadrilateral in that order, and each of its
edges supplies a supporting line.

Write $C_1=(z,d)$. Since the short generator has positive height
$\eta$, the minimum $v$-coordinate of $C$ is $d$. Contact with the
base gives $d=0$. For the next supporting line we compare the
increments of its linear functional along both generators.
On the left edge $\overline{L_1T_1}$, the functional
$su+(c-\lambda)v$ has minimum zero over $K$.
Its increments along the two generators of $C$ are
\[
 sp>0,\qquad -s\rho+(c-\lambda)\eta\ge0,
\]
where the latter follows from the upper bound in
\eqref{C-lambda-range} and $\cot\gamma=\rho/\eta$. Thus $C_1=(z,0)$
minimizes the functional on $C$, including when the short-generator
increment vanishes. Contact gives $sz=0$, hence $z=0$ and $C_1=T_1$.

The right edge $\overline{L_2T_3}$ has supporting equation
$hu+(\lambda-\tfrac14)v=h\lambda$, with $K$ on the side where
the left side is at most $h\lambda$. The increment along the
long generator is $hp>0$, and that along the short generator is
\[
 -h\rho+(\lambda-\tfrac14)\eta\ge0
\]
by the lower bound in \eqref{C-lambda-range}.
Thus $C_3=(p-\rho,\eta)$ is a maximizer, including when
this increment vanishes. Contact gives
\[
 h(p-\rho)+(\lambda-\tfrac14)\eta=h\lambda.
\]
Since $h>\eta$ by \eqref{C-branches}, this determines
$\lambda=\lambda_C$ as in \eqref{C-lambda} and fixes all
relative translations.
\end{proof}

Let $\widehat X_C$ be the placement in \eqref{C-placement},
so that in the original frame $T_1=L_2-\lambda_C e_{\theta_C}$.
Equality forces this placement. It remains to verify its contacts
and compute its hull area.

\begin{proposition}\label{prop:C-existence}
The placement $\widehat X_C$ satisfies $A_L(T,C)=A_C$, and its
hull is the strictly convex quadrilateral in \eqref{C-hull}.
On its base the points occur in the order $T_1,T_2,C_2,L_2$.
The points $C_3$ and $C_4$ lie in the relative interiors of
$\overline{L_2T_3}$ and $\overline{T_3L_1}$, respectively.
\end{proposition}
\begin{proof}
From \eqref{C-lambda} we have the exact identity
\[
 \lambda_C=p-\rho+\frac{\eta(p-\rho-1/4)}{h-\eta}.
\]
By \eqref{C-coarse} and the bounds for $\sqrt3$, we have
$0.780<p-\rho<0.782$, $0.433<h<0.43325$, and $0.096<\eta<0.097$.
The numerator and denominator of the fraction are positive, so
\[
 0.9<0.780+\frac{0.096(0.530)}{0.43325-0.096}
 <\lambda_C<0.782+\frac{0.097(0.532)}{0.433-0.097}<0.95.
\]
Also \eqref{C-coarse} gives $\cot\gamma=\rho/\eta<15/32$.
By Lemma~\ref{lem:C-root}, $s<0.08$ and
$c>1-0.08^2/2=0.9968$. Hence
\[
 \frac14+h\cot\gamma<0.46<\lambda_C,
 \qquad
 \lambda_C<0.95<\cos\theta-\sin\theta\cot\gamma.
\]
Together with \eqref{C-branches}, these give
\begin{equation}\label{C-orders}
 \frac12<p<\lambda_C,\qquad 0<s<\eta<h,\qquad
 \frac14+h\cot\gamma<\lambda_C<c-s\cot\gamma.
\end{equation}
The orders in \eqref{C-orders} verify the hypotheses of the
convexity calculation in Step~2 of Proposition~\ref{prop:rigidity}.
Thus $L_1,T_1,L_2,T_3$ form a strictly convex quadrilateral in that
order. Write $K_0$ for this quadrilateral. Its base contains $T_2$
and $C_2$ in the stated order, and \eqref{C-lambda} places $C_3$
on the line through $L_2,T_3$. Since $0<\eta<h$, it lies in the
relative interior of that edge.

It remains to place $C_4$ on the upper-left edge.
The line through $C_4=(-\rho,\eta)$ and $T_3=(1/4,h)$ is
\[
 (\sqrt3-4\eta)u-(1+4\rho)v=-\eta-\sqrt3\rho.
\]
The point $L_1=(\lambda_C-c,s)$ lies on this line precisely when
\[
 (\sqrt3-4\eta)c+(1+4\rho)s
   =(\sqrt3-4\eta)\lambda_C+\eta+\sqrt3\rho.
\]
The left side equals $\sqrt3p$ by \eqref{C-tie}, and the right
side equals $\sqrt3p$ by \eqref{C-lambda}. Thus $L_1,C_4,T_3$
are collinear, and $s<\eta<h$ puts $C_4$ in the relative interior
of $\overline{T_3L_1}$. All vertices of $T$ and $C$ therefore lie
in $K_0$. The defining vertices of $K_0$ belong to $L\cup T$,
so $K_0=\conv(L\cup T\cup C)$.

Finally, the diagonal $L$ divides $K_0$ into two triangles
with total height equal to the original vertical separation of
$T_1$ and $T_3$. Hence
\[
 A_L(T,C)=\area(K_0)=\frac12\left(\frac s4+hc\right)
                        =\frac{s+\sqrt3c}{8}=A_C.
\]
\end{proof}

\begin{remark}[Automatic last contact]\label{lem:autocontact}
Let $K_0$ be a full-dimensional convex polygon and $Q$ a nonempty
compact convex set whose support function agrees with that of $K_0$
at every edge normal except possibly $n_*$. If the corresponding
edge has length $\ell_*>0$, then by symmetry of mixed area and
\eqref{eq:mixeddef},
\[
 \area(K_0)-V(K_0,Q)=\frac{\ell_*}{2}(h_{K_0}-h_Q)(n_*).
\]
Thus $\area(K_0)=V(K_0,Q)$ forces agreement also at $n_*$. The
edge half-planes intersect in $K_0$, so $Q\subseteq K_0$ and
$Q$ meets the supporting line of every edge.
\end{remark}

\subsection{The sharp value and equality configurations}\label{subsec:C-symmetry}

We now consider placement directions modulo $(\pi,2\pi/3)$.
Recall the three nonidentity isometries preserving $L$ from
Section~\ref{sec:A},
\[
 \rho_\pi(x,y)=(1-x,-y),\qquad
 \sigma_\parallel(x,y)=(x,-y),\qquad
 \sigma_\perp(x,y)=(1-x,y).
\]

\begin{lemma}[Symmetry and chirality]\label{lem:C-lift}
For the mirror chirality, take the angular bound obtained by
reflecting the direct bound. Every pair minimizing the angular
bound for its chirality is carried to the mirror pair
$(\theta_C,\theta_C)$ modulo $(\pi,2\pi/3)$ by one of these
isometries or the identity. The four images of $\widehat X_C$
have the following directions and chiralities.
\begin{center}
\begin{tabular}{@{}llll@{}}
\toprule
placement & chirality & $\phi\pmod\pi$ & $\psi\pmod{2\pi/3}$\\
\midrule
$\widehat X_C$ & mirror & $\theta_C$ & $\theta_C$\\
$\rho_\pi\widehat X_C$ & mirror & $\theta_C$ & $\theta_C+\pi/3$\\
$\sigma_\parallel\widehat X_C$ & direct & $-\theta_C$ & $\pi/3-\theta_C$\\
$\sigma_\perp\widehat X_C$ & direct & $-\theta_C$ & $-\theta_C$\\
\bottomrule
\end{tabular}
\end{center}
\end{lemma}
\begin{proof}
For the triangle, $\rho_\pi$, $\sigma_\parallel$, and $\sigma_\perp$
act on $\psi$ by $\psi\mapsto\psi+\pi/3$, $\psi\mapsto\pi/3-\psi$,
and $\psi\mapsto-\psi$, respectively, modulo $2\pi/3$.
The half-turn preserves the parallelogram's chirality and its
long-side direction modulo $\pi$. Each reflection reverses its
chirality and sends $\phi$ to $-\phi$ modulo $\pi$.
Proposition~\ref{prop:C-angular} leaves precisely two full-period
triangle directions for the direct chirality, namely
$-\theta_C$ and $\pi/3-\theta_C$, with $\phi=-\theta_C$.
The half-turn interchanges them, and reflection gives the two
mirror cases. This proves the table and the reduction.
\end{proof}

\begin{theorem}\label{thm:C}
For independent isometric placements of $L,T,C$,
\[
 \min A_L(T,C)=A_C
   =\frac{\sqrt3\cos\theta_C+\sin\theta_C}{8},
\]
where $\theta_C$ is the unique solution of \eqref{C-tie} in $(0,\pi/6)$.
After fixing $L$, the minimizing body placements are exactly
\[
 \widehat X_C,\qquad \rho_\pi\widehat X_C,\qquad
 \sigma_\parallel\widehat X_C,\qquad
 \sigma_\perp\widehat X_C.
\]
They form one isometry orbit. For each of the four pairs of
directions and its chirality, the relative translations are
uniquely determined.

\end{theorem}
\begin{proof}
Propositions~\ref{prop:C-twoangle} and~\ref{prop:C-angular}
give the lower bound for direct placements. Reflection gives it
for mirror placements. Proposition~\ref{prop:C-existence}
proves attainment.
For any equality configuration, Lemma~\ref{lem:C-lift} reduces
the angles and chirality to those of $\widehat X_C$,
and Proposition~\ref{prop:C-equality} then fixes the translations.
Conversely, all four isometric images attain $A_C$.
They are distinct by the chirality and full-period angle data
in the table. Before fixing $L$, the minimizers therefore form
one global isometry orbit.

\end{proof}

\begin{figure}[htbp]
\centering
\begin{tikzpicture}[scale=6.0,line join=round,line cap=round]
\pgfmathsetmacro{\cp}{0.8253802030296}
\pgfmathsetmacro{\cr}{0.0442474362878}
\pgfmathsetmacro{\ce}{0.0968130618005}
\pgfmathsetmacro{\cc}{cos(0.075364388405676695*180/pi)}
\pgfmathsetmacro{\cs}{sin(0.075364388405676695*180/pi)}
\pgfmathsetmacro{\cl}{((sqrt(3)/4)*(\cp-\cr)-\ce/4)/(sqrt(3)/4-\ce)}
\coordinate (Cl) at ({\cl-\cc},\cs);
\coordinate (Cr) at (\cl,0);
\coordinate (Cb) at (0,0);
\coordinate (Ct) at (.5,0);
\coordinate (Cp) at (.25,{sqrt(3)/4});
\coordinate (CdI) at (\cp,0);
\coordinate (CdII) at ({\cp-\cr},\ce);
\coordinate (CdIII) at ({-\cr},\ce);
\fill[blue!8] (Cl)--(Cb)--(Cr)--(Cp)--cycle;
\draw[very thick,blue!65!black] (Cl)--(Cb)--(Cr)--(Cp)--cycle;
\fill[orange!18] (Cb)--(Ct)--(Cp)--cycle;
\fill[green!18] (Cb)--(CdI)--(CdII)--(CdIII)--cycle;
\draw[thick,orange!80!black] (Cb)--(Ct)--(Cp)--cycle;
\draw[thick,green!60!black] (Cb)--(CdI)--(CdII)--(CdIII)--cycle;
\draw[very thick] (Cl)--(Cr);
\foreach \t in {Cl,Cr,Cb,Ct,Cp,CdI,CdII,CdIII} \fill (\t) circle (.007);
\node[below left,xshift=-4pt,font=\small] at (Cl) {$L_1$};
\node[below,font=\small] at (Cr) {$L_2$};
\node[below,font=\small] at (Cb) {$T_1=C_1$};
\node[below,font=\small] at (Ct) {$T_2$};
\node[above,font=\small] at (Cp) {$T_3$};
\node[below,font=\small] at (CdI) {$C_2$};
\node[right,font=\small] at (CdII) {$C_3$};
\node[above left,xshift=-6pt,font=\small] at (CdIII) {$C_4$};
\end{tikzpicture}
\caption{The minimizing placement $\widehat X_C$ in the triangle
frame. The obtuse corner $C_1$ coincides with $T_1$, and
$C_2,C_3,C_4$ lie in the relative interiors of $\overline{T_1L_2}$,
$\overline{L_2T_3}$, and $\overline{T_3L_1}$, respectively.
The segment $L$ is a diagonal of the hull.}
\label{fig:C-phase}
\end{figure}
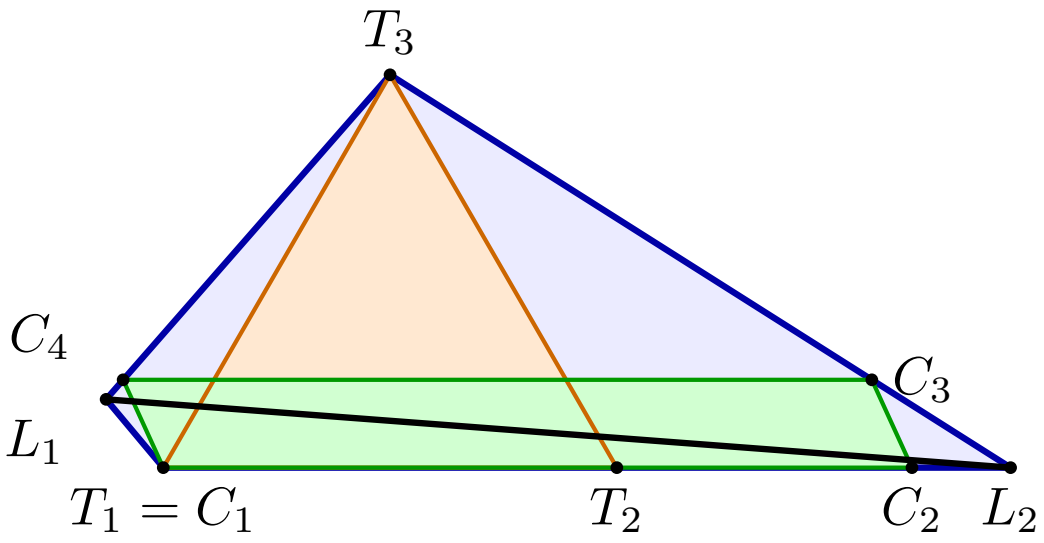

By Proposition~\ref{prop:C-existence}, the four distinct points
on the base in Figure~\ref{fig:C-phase} are $T_1=C_1,T_2,C_2,L_2$ in this order, with $C_1$
the obtuse corner of $C$. The remaining body vertices
$L_1,C_3,C_4,T_3$ have heights $s,\eta,\eta,h$, respectively.
By \eqref{C-orders}, $0<s<\eta<h$, and $C_3\ne C_4$.
Thus $T_1=C_1$ is the only coincidence among the nine body vertices,
and all eight distinct points lie on the quadrilateral boundary.

A supporting line through the middle of three distinct collinear
boundary points must contain the two outer points, since both
lie in its closed half-plane. The three points therefore lie on
one edge. The edge $\overline{L_1T_1}$ contains only its endpoints.
The remaining edges $\overline{T_1L_2}$, $\overline{L_2T_3}$,
and $\overline{T_3L_1}$ contain the following sets, respectively
\[
 \{T_1,T_2,C_2,L_2\},\qquad
 \{L_2,C_3,T_3\},\qquad
 \{T_3,C_4,L_1\}.
\]
Their supporting lines are the only lines containing at least
three distinct body vertices, giving exactly $\binom43+1+1=6$
collinear triples.

The minimizing hulls for the fixed rectangle of Theorem~\ref{thm:A}
and for the parallelogram of Theorem~\ref{thm:C} are both quadrilaterals.
In the parallelogram placement the long side extends beyond $T_2$,
and $T_1=C_1$ is the sole vertex coincidence. The oblique short side
gives the projection constraints in \eqref{C-lambda-range} and
enters the last-contact equation.
The value $A_C$ is below the value in Theorem~\ref{thm:A},
so this triple does not improve the universal-cover lower
bound already supplied by $L,T,R$.

\Needspace{18\baselineskip}
\section*{Acknowledgements}

The author is supported by the Centre of Excellence in Mathematics, the Commission on Higher Education, Thailand.

\section*{Generative AI disclosure}

This work was developed with substantial assistance from large
language models, primarily ChatGPT (OpenAI) and Claude (Anthropic).
Through extensive mathematical discussions, these tools contributed
to the exploration of candidate configurations, the discovery and
development of proof strategies, the checking of mathematical
arguments, and the preparation of the manuscript. Their assistance
was instrumental in resolving geometric optimization problems that
had remained open since the author's earlier work on Moser's worm
problem. The author takes full responsibility for the mathematical
results and their presentation.


\begin{thebibliography}{99}

\bibitem{AC12} H.-K.~Ahn and O.~Cheong,
\emph{Aligning two convex figures to minimize area or perimeter},
Algorithmica \textbf{62} (2012), 464--479.
\href{https://doi.org/10.1007/s00453-010-9466-1}{doi:10.1007/s00453-010-9466-1}.

\bibitem{FR50} I.~F\'ary and L.~R\'edei,
\emph{Der zentralsymmetrische Kern und die zentralsymmetrische
H\"ulle von konvexen K\"orpern},
Math. Ann. \textbf{122} (1950), 205--220.
\href{https://doi.org/10.1007/BF01342966}{doi:10.1007/BF01342966}.

\bibitem{JA26} M.~K.~Jung and H.-K.~Ahn,
\emph{Smallest convex hulls of polygons},
in 34th Annual European Symposium on Algorithms (ESA 2026),
LIPIcs \textbf{388} (2026), 44:1--44:20.
\href{https://doi.org/10.4230/LIPIcs.ESA.2026.44}{doi:10.4230/LIPIcs.ESA.2026.44}.

\bibitem{Keller26} E.~Keller,
\emph{Improved bounds for universal convex covers of unit arcs},
\href{https://arxiv.org/abs/2609.21968v1}{arXiv:2609.21968v1} (2026).

\bibitem{KPS13} T.~Khandhawit, D.~Pagonakis, and S.~Sriswasdi,
\emph{Lower bound for convex hull area and universal cover problems},
Internat. J. Comput. Geom. Appl. \textbf{23} (2013), no.~3, 197--212.
\href{https://doi.org/10.1142/S0218195913500076}{doi:10.1142/S0218195913500076}.

\bibitem{KS09} T.~Khandhawit and S.~Sriswasdi,
\emph{An improved lower bound for Moser's worm problem},\newline
\href{https://arxiv.org/abs/math/0701391v2}{arXiv:math/0701391v2} (2009).

\bibitem{Mazur26} L.~Mazur,
\href{https://www.proofatlas.ai/papers/moser-worm-mixed-area-lower-bound/Moser_Worm_Mixed_Area_Lower_Bound_2026-09-02.pdf}{\emph{A mixed-area lower bound for Moser's convex worm problem}},
preprint, 2 September 2026.

\bibitem{MoserProblems} L.~Moser,
\emph{Poorly formulated unsolved problems of combinatorial geometry},
mimeographed problem list, undated. Reprinted in
W.~O.~J. Moser,
\href{https://doi.org/10.1016/0166-218X(91)90071-4}{\emph{Problems, problems, problems}},
Discrete Appl. Math. \textbf{31} (1991), no.~2, 201--225.

\bibitem{Mov25} Y.~Movshovich,
\href{https://doi.org/10.1007/s40879-025-00851-8}{\emph{Recent advances in the worm problem}},
Eur. J. Math. \textbf{11} (2025), article 71.

\bibitem{PBAA16} D.~Park, S.~W.~Bae, H.~Alt, and H.-K.~Ahn,
\emph{Bundling three convex polygons to minimize area or perimeter},
Comput. Geom. \textbf{51} (2016), 1--14.
\href{https://doi.org/10.1016/j.comgeo.2015.10.003}{doi:10.1016/j.comgeo.2015.10.003}.

\bibitem{Schneider14} R.~Schneider,
\emph{Convex bodies: the Brunn--Minkowski theory}, 2nd expanded ed.,
Cambridge University Press, 2014.
\end{thebibliography}
\end{document}